\documentclass[11pt,reqno]{amsart}

\usepackage{amsaddr}
\usepackage{color}
\usepackage{comment}
\usepackage{ulem}

\def\disp{\displaystyle}
\def\R{\mathbb{R}}
\def\N{\mathbb{N}}
\def\bbC{\mathbb{C}}
\def\Z{\mathbb{Z}}

\def\e{\varepsilon}
\def\calM{\mathcal{M}}
\def\calA{\mathcal{A}}

\def\tphi{\tilde{\phi}}
\def\tlambda{\tilde{\lambda}}
\def\hlambda{\hat{\lambda}}
\def\halpha{\hat{\alpha}}
\def\tkappa{\tilde{\kappa}}

\def\tXi{\tilde{\Xi}}

\def\talpha{\tilde{\alpha}}
\def\twp{\tilde{\wp}}

\DeclareMathOperator{\sn}{sn}
\DeclareMathOperator{\cn}{cn}
\DeclareMathOperator{\dn}{dn}
\DeclareMathOperator{\sech}{sech}
\DeclareMathOperator{\sgn}{sgn}

\theoremstyle{plain}
	\newtheorem{theorem}{Theorem}[section]
	\newtheorem{lemma}[theorem]{Lemma}
	\newtheorem{corollary}[theorem]{Corollary}
	
	\newtheorem{proposition}[theorem]{Proposition}
	\newtheorem{remark}[theorem]{Remark}

	\newtheorem{example}[theorem]{Example}
\theoremstyle{plain}

\makeatletter
 \@addtoreset{equation}{section}
\makeatother

\begin{document}
\title[The Lam\'{e} equation on a circle]{
The Lam\'{e} equation on a circle and\\
applications to singular limit eigenvalue problems
}

\author{Yasuhito Miyamoto$^*$}
\email{miyamoto@ms.u-tokyo.ac.jp}
\thanks{${}^*$Corresponding author}
\thanks{ORCiD of YM is 0000-0002-7766-1849}
\thanks{YM was supported by JSPS KAKENHI Grant Number 24K00530.}
\address{Graduate School of Mathematical Sciences, The University of Tokyo,\\
 3-8-1 Komaba, Meguro-ku, Tokyo 153-8914, Japan\\
{\rm{\texttt{miyamoto@ms.u-tokyo.ac.jp}}}
}

\author{Kouichi Takemura}
\email{takemura.kouichi@ocha.ac.jp}
\thanks{ORCiD of KT is 0000-0001-6196-0994}
\thanks{KT was supported by JSPS KAKENHI Grant Number 22K03368.}
\address{Department of Mathematics, Ochanomizu University,\\
 2-1-1 Otsuka, Bunkyo-ku, Tokyo 112-8610, Japan\\
{\rm{\texttt{takemura.kouichi@ocha.ac.jp}}}
}

\author{Tohru Wakasa}
\email{wakasa@mns.kyutech.ac.jp}
\thanks{ORCiD of TW is 0000-0002-1016-0804}
\thanks{TW was supported by JSPS KAKENHI Grant Number 24K06814.}
\address{Department of Basic Sciences, Kyushu Institute of Technology,\\
Sensuicho, Tobata-ku, Kitakyushu, Fukuoka 804-8550,
Japan\\
{\rm{\texttt{wakasa@mns.kyutech.ac.jp}}}
}

\begin{abstract}
Let $n\in\{1,2,\ldots\}$, $\ell\in\{1,2\}$ and $0<k<1$.
We are concerned with the eigenvalues of the Lam\'{e} equation of the form
\[
-\phi''+\ell(\ell+1)\left\{
e_3+k^2\sn^2(x,k)
\right\}\phi=\lambda\phi\ \textrm{for}\ x\in \R/2nK(k)\Z,
\]
where $e_3:=-(1+k^2)/3$ is a constant, $\sn(x,k)$ denotes Jacobi's elliptic function and $K(k)$ denotes the complete elliptic integral of the first kind.
Using integral representations of two independent solutions, we obtain exact expressions of all eigenvalues and establish asymptotic formulas for all eigenvalues as $k\to 1$.
It is known that the Lam\'{e} equation appears as a linearized eigenvalue problem of important semilinear elliptic equations including the Allen-Cahn equation, a scalar field equation and the sine-Poisson equation.
We also establish asymptotic formulas for the eigenvalues of the linearization of various boundary value problems of semilinear elliptic equations.
\end{abstract}

\date{\today}
\subjclass[2020]{34A05; 34B05; 34B15; 35K57.}
\keywords{Asymptotic formula for the eigenvalue; Singularly perturbed elliptic problems; Linearized eigenvalue problems; Jacobi's elliptic functions; Complete elliptic integrals}
\maketitle

\section{Introduction and main theorems}
Let $n\ge 1$ and $\ell\ge 1$ be positive integers and let $0<k<1$.
We are concerned with the Lam\'{e} equation of the form
\begin{equation}\label{lame}
-\phi''+\ell(\ell+1)\left\{e_3+k^2\sn^2(x,k)\right\}\phi=\lambda\phi\ \textrm{for}\ x\in X^{(n)}_k,
\end{equation}
where $e_3:=-(1+k^2)/3$ is a constant, $\sn(x,k)$ denotes Jacobi's elliptic function, $K(k)$ denotes the complete elliptic integral of the first kind and the domain is a circle
\[
X^{(n)}_k:=\R/2nK(k)\Z.
\]
In this paper we frequently use the complete elliptic integral of the first kind $K(k)$, the Jacobi elliptic functions $\sn(x,k)$, $\cn(x,k)$ and $\dn(x,k)$ and the Weierstrass elliptic function $\wp(z)$.
Definitions and basic properties of elliptic functions and elliptic integrals are summarized in Section 7 of the present paper.
Hereafter, $\sn x$, $\cn x$ and $\dn x$ stand for $\sn(x,k)$, $\cn(x,k)$ and $\dn(x,k)$, respectively.

The Lam\'{e} equation appears in various contexts of mathematical sciences.
One of the main concerns for the Lam\'{e} equation is spectra of the corresponding operator
\[
H:=-\frac{d^2}{dx^2}+\ell(\ell+1)\left(e_3+k^2\sn^2x\right).
\]
The eigenvalue problem (\ref{lame}) is classical.
However, detailed descriptions of the eigenvalues of (\ref{lame}) seem to be unknown, because various integral formulas related to complete elliptic integrals given in Subsection~7.4 are needed and they were found recently.
The first aim of the present paper is to obtain asymptotic formulas for all eigenvalues of $H$ on $L^2(X^{(n)}_k)$ as $k\to 1$ in the case $\ell=1,2$.
When $\ell=1$, the following expression of (\ref{lame}) is useful:
\begin{equation}\label{l=1}
-\phi''+\left(-1-k^2+2k^2\sn^2x\right)\phi=\alpha\phi\ \textrm{for}\ x\in X^{(n)}_k,
\end{equation}
where $\alpha:=\lambda-(\ell^2+\ell-3)e_3$ is a new spectral parameter for (\ref{l=1}).
The first main result is the following:
\begin{theorem}[{$\ell=1$}]\label{AT}
Let $n\ge 1$.
Let $\{\alpha^{(n)}_j\}_{j=0}^{\infty}$, $\alpha^{(n)}_0<\alpha^{(n)}_1\le\alpha^{(n)}_2\le\cdots$, be the eigenvalues of (\ref{l=1}). Then the following hold:\\
(i) The first eigenpair is given by
\[
\alpha^{(n)}_0=-1,\qquad \phi_0(x)=\dn x,
\]
and $\alpha_0^{(n)}$ is simple.
If $n$ is even, then the following two pairs are eigenpairs:
\begin{alignat*}{2}
\alpha^{(n)}_{n-1}&=-k^2,\qquad       &\phi_{n-1}(x)&=\cn x,\\
\alpha^{(n)}_{n}&=0,     \qquad      &\phi_{n}(x)&=\sn x,
\end{alignat*}
and the two eigenvalues $\alpha^{(n)}_{n-1}$ and $\alpha^{(n)}_n$ are simple.\\
(ii) The other eigenvalues have multiplicity $2$.
Moreover, as $k\to 1$,
\[
\alpha^{(n)}_{2j-1}=\alpha^{(n)}_{2j}=
\begin{cases}
-1+\sin^2\left(\frac{j\pi}{n}\right)(1-k^2)+o(1-k^2) & \textrm{for}\ j\in\{1,2,\ldots,[\frac{n-1}{2}]\},\\
\frac{(2j-n)^2\pi^2}{4n^2}\frac{1}{K(k)^2}+o\left(\frac{1}{K(k)^2}\right) & \textrm{for}\ j\in\{[\frac{n+2}{2}],[\frac{n+2}{2}]+1,\ldots\}.
\end{cases}
\]
\end{theorem}
Although the three eigenvalues $\alpha^{(n)}_0$, $\alpha^{(n)}_{n-1}$ and $\alpha^{(n)}_n$ given in Theorem~\ref{AT}~(i) and associated eigenfunctions, which are called the Lam\'{e} functions, are well known, we include them to cover all the eigenvalues.
\begin{remark}
(i) If $n$ is odd, then $\alpha^{(n)}_0$ is simple and the other eigenvalues have multiplicity $2$, {\it i.e.,} 
$\alpha^{(n)}_1=\alpha^{(n)}_2<\alpha^{(n)}_3=\alpha^{(n)}_4<\alpha^{(n)}_5=\alpha^{(n)}_6<\cdots$.
Note that neither $-k^2$ nor $0$ is an eigenvalue.
If $n$ is even, then $\alpha^{(n)}_0$, $\alpha^{(n)}_{n-1}$ and $\alpha^{(n)}_n$ are simple and the other eigenvalues have multiplicity $2$.\\
(ii) The spectral set of (\ref{l=1}) on $L^2(\R)$ is
\begin{equation}\label{S1R1E1}
[-1,-k^2]\cup[0,\infty).
\end{equation}
All eigenvalues in Theorem~\ref{AT} are on this set.\\
(iii) As $k\to 1$, the first $n$ eigenvalues are on the first spectral band of (\ref{S1R1E1}) and they converge to $-1$.
The other eigenvalues are on the second spectral band of (\ref{S1R1E1}) and they converge to $0$.
\end{remark}

When $\ell=2$, (\ref{lame}) becomes the following:
\begin{equation}\label{l=2}
-\phi''+\left(-2-2k^2+6k^2\sn^2x\right)\phi=\lambda\phi\ \textrm{for}\ x\in X^{(n)}_k.
\end{equation}
In this case we do not change the spectral parameter $\lambda$.
The second main result is the following:
\begin{theorem}[{$\ell=2$}]\label{BT}
Let $n\ge 1$.
Let $\{\lambda^{(n)}_j\}_{j=0}^{\infty}$, $\lambda^{(n)}_0<\lambda^{(n)}_1\le\lambda^{(n)}_2\le\cdots$, be the eigenvalues of (\ref{l=2}).
Then the following hold:\\
(i) The following three pairs are eigenpairs:
\begin{alignat*}{2}
\lambda^{(n)}_0&=-2\sqrt{1-k^2+k^4},\qquad       &\phi_0(x)&=1+k^2+\sqrt{1-k^2+k^4}-3k^2\sn^2x,\\
\lambda^{(n)}_{2n-1}&=2-k^2,     \qquad      &\phi_{2n-1}(x)&=\sn x\cn x,\\
\lambda^{(n)}_{2n}&=2\sqrt{1-k^2+k^4},\qquad &\phi_{2n}(x)&=1+k^2-\sqrt{1-k^2+k^4}-3k^2\sn^2x,
\end{alignat*}
and three eigenvalues $\lambda^{(n)}_0$, $\lambda^{(n)}_{2n-1}$ and $\lambda^{(n)}_{2n}$ are simple.
If $n$ is even, then the following two pairs are also eigenpairs:
\begin{alignat*}{2}
\lambda^{(n)}_{n-1}&=-1-k^2,     \qquad  &\phi_{n-1}(x)&=\dn x\cn x,\\
\lambda^{(n)}_{n}&=-1+2k^2, \qquad &\phi_{n}(x)&=\dn x\sn x,
\end{alignat*}
and two eigenvalues $\lambda^{(n)}_{n-1}$ and $\lambda^{(n)}_{n}$ are simple.\\
(ii) The other eigenvalues have multiplicity $2$. Moreover, as $k\to 1$,
\[
\lambda^{(n)}_{2j-1}=\lambda^{(n)}_{2j}=
\begin{cases}
-2+(1-k^2)-\frac{3}{4}\cos^2\left(\frac{j\pi}{n}\right)(1-k^2)^2+o((1-k^2)^2) & \textrm{for}\ j\in\{1,2,\ldots,[\frac{n-1}{2}]\},\\
1+\left(1-3\sin^2\left(\frac{j\pi}{n}\right)\right)(1-k^2)+o(1-k^2) & \textrm{for}\ j\in\{[\frac{n+2}{2}],\ldots,n-1\},\\
2+\frac{(j-n)^2\pi^2}{n^2}\frac{1}{K(k)^2}+o\left(\frac{1}{K(k)^2}\right) & \textrm{for}\ j\in\{n+1,n+2,\ldots\}.
\end{cases}
\]
\end{theorem}
Although the five eigenvalues given in Theorem~\ref{BT}~(i) and corresponding eigenfunctions are well known, we include them to cover all the eigenvalues.
\begin{remark}
(i) If $n$ is odd, then $\lambda^{(n)}_0$, $\lambda^{(n)}_{2n-1}$ and $\lambda^{(n)}_{2n}$ are simple and the other eigenvalues have a multiplicity $2$.
Note that neither $-1-k^2$ nor $-1+2k^2$ is an eigenvalue.
If $n$ is even, then $\lambda^{(n)}_0$, $\lambda^{(n)}_{n-1}$, $\lambda^{(n)}_n$, $\lambda^{(n)}_{2n-1}$ and $\lambda^{(n)}_{2n}$ are simple and other eigenvalues have a multiplicity $2$.\\
(ii) The spectral set of (\ref{l=2}) on $L^2(\R)$ is
\begin{equation}\label{S1R2E1}
[-2\sqrt{1-k^2+k^4},-1-k^2]\cup[-1+2k^2,2-k^2]\cup[2\sqrt{1-k^2+k^4},\infty).
\end{equation}
All eigenvalues in Theorem~\ref{BT} are on this set.\\
(iii) It follows from Theorem~\ref{BT} that the first $n$ eigenvalues are on the first spectral band of (\ref{S1R2E1}) and they converge to $-2$ ($k\to 1$).
The second $n$ eigenvalues are on the second spectral band and they converge to $1$.
The other eigenvalues are on the third spectral band and they converge to $2$.
\end{remark}

The second aim of the present paper is applications of Theorems~\ref{AT} and \ref{BT} to singularly perturbed nonlinear elliptic problems.
It was found in \cite{LMT92} that the Lam\'{e} equation {appears} as linearized eigenvalue problems of important semilinear elliptic equations, namely
\begin{itemize}
\item the Allen-Cahn equation $\e^2u''+u-u^3=0$, ($\ell=2$),
\item the scalar field equation $\e^2u''-u+u^3=0$, ($\ell=2$),
\item the sine-Poisson equation $\e^2u''+\sin u=0$, ($\ell=1$).
\end{itemize}
However, only special eigenvalues, which are given by Theorems~\ref{AT}~(i) and \ref{BT}~(i), were studied in \cite{LMT92}.

Let us explain some details of our results here.
For example, we consider the Allen-Cahn equation on $[0,1)$ with periodic boundary condition:
\begin{equation}\label{S1E7}
\e^2u''+u-u^3=0\ \textrm{for}\ y\in\R/\Z,
\end{equation}
where $u(y)$ is an unknown function.
All nontrivial solutions of (\ref{S1E7}) can be written as
\begin{equation}\label{S1E8}
\e:=\frac{1}{4m\sqrt{1+k^2}K(k)}\ \textrm{and}\ 
u^{\pm}_m(y):=\pm\sqrt{\frac{2k^2}{1+k^2}}\sn(4mK(k)y+y_0)
\end{equation}
for $m=1,2,\ldots$ and $0<k<1$.
We consider the case $y_0=0$.
The linearized eigenvalue problem becomes
\begin{equation}\label{S1E9}
\e^2\psi''+\left\{1-3(u^{\pm}_m(y))^2\right\}\psi=-\mu\psi\ \textrm{for}\ y\in \R/\Z,
\end{equation}
where $\psi(y)$ is an unknown function.
Let $x:=4mK(k)y$ and $\phi(x):=\psi(y)$.
Then, (\ref{S1E9}) is equivalent to
\begin{equation}\label{S1E10}
-\phi''+\left(-2-2k^2+6k^2\sn^2x\right)\phi=(1+k^2)(\mu-1)\phi\ \textrm{for}\ x\in \R/4mK(k)\Z.
\end{equation}
Note that $\ell=2$ because $\ell(\ell+1)=6$.
Let $n=2m$.
Then, (\ref{S1E10}) is equivalent to (\ref{l=2}) with $(1+k^2)(\mu-1)=\lambda$.
Therefore, each eigenvalue $\mu^{(m)}_j$, $j\ge 0$, of (\ref{S1E10}) is given by
\begin{equation}\label{S1E11}
\mu^{(m)}_j=\frac{\lambda^{(2m)}_j}{1+k^2}+1\ \textrm{for}\ j=0,1,2,\ldots.
\end{equation}
Now, we can obtain asymptotic formulas of the eigenvalues of (\ref{S1E9}), using Theorem~\ref{BT} and (\ref{S1E11}).
\begin{corollary}\label{S1C1}
Let $m\ge 1$.
Let $\{\mu^{(m)}_j\}_{j=0}^{\infty}$ denote the eigenvalues of (\ref{S1E9}).
Then the following hold:\\
(i) The eigenvalues $\mu^{(m)}_0$, $\mu^{(m)}_{2m-1}$, $\mu^{(m)}_{2m}$, $\mu^{(m)}_{4m-1}$ and $\mu^{(m)}_{4m}$ are simple and they are given by
\begin{gather*}
\mu^{(m)}_0=1-2\frac{\sqrt{1-k^2+k^4}}{1+k^2},\ \mu^{(m)}_{2m-1}=0,\ 
\mu^{(m)}_{2m}=\frac{3k^2}{1+k^2},\\
\mu^{(m)}_{4m-1}=\frac{3}{1+k^2},\ \mu^{(m)}_{4m}=1+2\frac{\sqrt{1-k^2+k^4}}{1+k^2}.
\end{gather*}
(ii) The other eigenvalues have multiplicity $2$. Moreover, as $k\to 1$,
\[
\mu^{(m)}_{2j-1}=\mu^{(m)}_{2j}=
\begin{cases}
-\frac{3}{8}\cos^2\left(\frac{j\pi}{2m}\right)(1-k^2)^2+o((1-k^2)^2) & \textrm{for}\  j\in\{1,2,\ldots,m-1\},\\
\frac{3}{2}+\frac{3}{4}\cos\left(\frac{j\pi}{m}\right)(1-k^2)+o(1-k^2) & \textrm{for}\ j\in\{m+1,\ldots,2m-1\},\\
2+\frac{(j-2m)^2\pi^2}{8m^2}\frac{1}{K(k)^2}+o\left(\frac{1}{K(k)^2}\right) & \textrm{for}\ j\in\{2m+1,2m+2,\ldots\}.
\end{cases}
\]
\end{corollary}

We consider the limit $k\to 1$.
Since $\sqrt{1+k^2}K(k)$ is increasing in $k$ and $\sqrt{1+k^2}K(k)\to\infty$, by (\ref{S1E8}) we see that $k\to 1$ is equivalent to $\e\to 0$.
Hence, (\ref{S1E9}) is the so-called singular limit eigenvalue problem.
A singular limit of a solution as $\e\to 0$ appears in many branches of mathematical sciences, and the asymptotic formula of the eigenvalue $\mu_j^{(m)}$ as $\e\to 0$ has attracted a great attention.
For example, the asymptotic formula of the eigenvalue as $\e\to 0$ plays a crucial role 
in a limit of energy of various models in quantum physics \cite{FOT90,LMT92,MS88,SVPD95},
in very slow dynamics in coarsening phenomena of the Allen-Cahn (real Ginzburg-Landau) equation \cite{CP89,ER98}
and in a metastability of spiky stationary patterns of the shadow Gierer-Meinhardt system in morphogenesis \cite{IW00,GK02}.
By Lemma~\ref{SAL2} we have
\begin{equation}\label{S1E11_0}
\sqrt{1-k^2}K(k)\to 0\ \textrm{as}\ k\to 1.
\end{equation}
Using (\ref{S1E8}), (\ref{S1E11_0}) and Lemma~\ref{SAL2}, we obtain the following: As $\e\to 0$,
\begin{equation}\label{S1E11_1}
\frac{1}{K(k)}=4\sqrt{2}m\e(1+o(1))\ \textrm{and}\ 
1-k^2=16e^{-\frac{1}{2\sqrt{2}m\e}}(1+o(1)).
\end{equation}
By (\ref{S1E11_1}) and Corollary~\ref{S1C1} we can obtain the following asymptotic formulas: As $\e\to 0$,
\begin{equation}\label{AF1}
\begin{cases}
\mu^{(m)}_0=-96e^{-\frac{1}{\sqrt{2}m\e}}+o(e^{-\frac{1}{\sqrt{2}m\e}}),\\
\mu^{(m)}_{2j-1}=\mu^{(m)}_{2j}=-96\cos^2\left(\frac{j\pi}{2m}\right)e^{-\frac{1}{\sqrt{2}m\e}}+o(e^{-\frac{1}{\sqrt{2}m\e}})&
\!\!\!\!\!\!\!\!\!\!\!\!\!\!\!\!\!\!\!\!\!\!\!\!\!\!\!\!\!\!\!\!\!\!\!\!\!\!\!\!\!\!\!\!\!\!\!\!\textrm{for}\ j\in\{1,2,\ldots,m-1\},\\
\mu^{(m)}_{2m-1}=0,\ \mu^{(m)}_{2m}=\frac{3}{2}-12e^{-\frac{1}{2\sqrt{2}m\e}}+o(e^{-\frac{1}{2\sqrt{2}m\e}}),\\
\mu^{(m)}_{2j-1}=\mu^{(m)}_{2j}=\frac{3}{2}+12\cos\left(\frac{j\pi}{m}\right)e^{-\frac{1}{2\sqrt{2}m\e}}+o(e^{-\frac{1}{2\sqrt{2}m\e}})&
\!\!\!\!\!\!\!\!\!\!\!\!\!\!\!\!\!\!\!\!\!\!\!\!\!\!\!\!\!\!\!\!\!\!\!\!\!\!\!\!\!\!\!\!\!\!\!\!\textrm{for}\ j\in\{m+1,m+2,\ldots,2m-1\},\\
\mu^{(m)}_{4m-1}=\frac{3}{2}+12e^{-\frac{1}{2\sqrt{2}m\e}}+o(e^{-\frac{1}{2\sqrt{2}m\e}}),\ 
\mu^{(m)}_{4m}=2+96e^{-\frac{1}{\sqrt{2}m\e}}+o(e^{-\frac{1}{\sqrt{2}m\e}}),\\
\mu^{(m)}_{2j-1}=\mu^{(m)}_{2j}=2+4(j-2m)^2\pi^2\e^2+o(\e^2)&
\!\!\!\!\!\!\!\!\!\!\!\!\!\!\!\!\!\!\!\!\!\!\!\!\!\!\!\!\!\!\!\!\!\!\!\!\!\!\!\!\!\!\!\!\!\!\!\!\textrm{for}\ j\in\{2m+1,2m+2,\ldots\}.
\end{cases}
\end{equation}
In summary the eigenvalue relation (\ref{S1E11}) is crucial to obtain (\ref{AF1}).

We show that the eigenvalues for both Dirichlet and Neumann problems can be expressed by using eigenvalues for periodic problems.
For example, we consider the Neumann problem
\[
\begin{cases}
\e^2u''+u-u^3=0 & \textrm{for}\ 0<y<1,\\
u'(0)=u'(1)=0.
\end{cases}
\]
All nontrivial solutions can be expressed as
\begin{equation}\label{S1E11+}
\e:=\frac{1}{2m\sqrt{1+k^2}K(k)}\ \textrm{and}\ 
u^{\pm}_m(y):=\pm\sqrt{\frac{2k^2}{1+k^2}}
\sn\left((2my+1)K(k)\right)
\end{equation}
for $m=1,2,\ldots$ and $0<k<1$.
The first three eigenvalues $\mu^{(1)}_j$, $j\in\{0,1,2\}$, for $1$-mode solutions  $u^{\pm}_1(y)$ were obtained in \cite{W06}.
We will see in (2) of Subsection~6.1 that the three eigenvalues correspond to $\lambda_0$, $\lambda_n$ and $\lambda_{2n}$ in Theorem~\ref{BT}~(i).
In \cite{WY15} exact expressions of the other eigenvalues were obtained and asymptotic formulas were established.
Now, we show that the same asymptotic formula as in \cite{WY15} can be obtained by Theorem~\ref{BT}.
Let $\{\mu^{(m)}_j\}_{j=0}^{\infty}$ denote the eigenvalues of the associated eigenvalue problem
\begin{equation}\label{S1E12}
\begin{cases}
\e^2\psi''+\left\{1-3(u^{\pm}_m(y))^2\right\}\psi=-\mu\psi & \textrm{for}\ 0<y<1,\\
\psi'(0)=\psi'(1)=0.
\end{cases}
\end{equation}
In Subsection~6.1 we prove the following eigenvalue relation
\begin{equation}\label{S1E11++}
\mu^{(m)}_j=\frac{\lambda^{(2m)}_{2j}}{1+k^2}+1\ \textrm{for}\ j=0,1,2,\ldots.
\end{equation}
Using (\ref{S1E11++}) and Theorem~\ref{BT}, we obtain the following:
\begin{corollary}\label{S1C2}
Let $\{\mu^{(m)}_j\}_{j=0}^{\infty}$ denote the eigenvalues of (\ref{S1E12}).
Then, every eigenvalue is simple and the following hold:\\
(i) Three eigenvalues $\mu^{(m)}_0$, $\mu^{(m)}_{m}$ and $\mu^{(m)}_{2m}$ are given by
\[
\mu^{(m)}_0=1-2\frac{\sqrt{1-k^2+k^4}}{1+k^2},\ \mu^{(m)}_{m}=\frac{3k^2}{1+k^2},\ 
\mu^{(m)}_{2m}=1+2\frac{\sqrt{1-k^2+k^4}}{1+k^2}.
\]
(ii) The other eigenvalues satisfy the following: As $k\to 1$,
\[
\mu^{(m)}_j=
\begin{cases}
-\frac{3}{8}\cos^2\left(\frac{j\pi}{2m}\right)(1-k^2)^2+o((1-k^2)^2) & \textrm{for}\  j\in\{1,2,\ldots,m-1\},\\
\frac{3}{2}+\frac{3}{4}\cos\left(\frac{j\pi}{m}\right)(1-k^2)+o(1-k^2) & \textrm{for}\ j\in\{m+1,\ldots,2m-1\},\\
2+\frac{(j-2m)^2\pi^2}{8m^2}\frac{1}{K(k)^2}+o\left(\frac{1}{K(k)^2}\right) & \textrm{for}\ j\in\{2m+1,2m+2,\ldots\}.
\end{cases}
\]
\end{corollary}
Note that neither $\lambda^{(2m)}_{2m-1}$ nor $\lambda^{(2m)}_{4m-1}$ is used in the Neumann problem.
By (\ref{S1E11_0}), (\ref{S1E11+}) and Lemma~\ref{SAL2} we obtain the following: As $\e\to 0$,
\begin{equation}\label{S1E13}
\frac{1}{K(k)}=2\sqrt{2}m\e(1+o(1))\ \textrm{and}\ 
1-k^2=16e^{-\frac{1}{\sqrt{2}m\e}}(1+o(1)).
\end{equation}
By (\ref{S1E13}) and Corollary~\ref{S1C2} we obtain the following asymptotic formulas: As $\e\to 0$,
\begin{equation}\label{AF2}
\mu^{(m)}_j=
\begin{cases}
-96\cos^2\left(\frac{j\pi}{2m}\right)e^{-\frac{\sqrt{2}}{m\e}}+o(e^{-\frac{\sqrt{2}}{m\e}}) & \textrm{for}\ j\in\{0,1,\ldots,m-1\},\\
\frac{3}{2}-12\cos\left(\frac{(j-m)\pi}{m}\right)e^{-\frac{1}{\sqrt{2}m\e}}+o(e^{-\frac{1}{\sqrt{2}m\e}}) & \textrm{for}\ j\in\{m,m+1,\ldots,2m-1\},\\
2+(j-2m)^2\pi^2\e^2+o(\e^2) & \textrm{for}\ j\in\{2m,2m+1,\ldots\}.
\end{cases}
\end{equation}
These formulas are the same as \cite[Theorems 1.1 and 1.2]{WY15}.

The Neumann problem
\[
\begin{cases}
\e^2u''+\sin u=0 & \textrm{for}\ 0<y<1,\\
u'(0)=u'(1)=0
\end{cases}
\]
was studied in \cite{WY08}.
This problem has nontrivial solutions
\begin{equation}\label{S1E14}
\e:=\frac{1}{2mK(k)}\ \textrm{and}\ 
u_m^{\pm}(y):=\pm 2\sin^{-1}\left( k\sn((2my+1)K(k))\right)
\end{equation}
for $m=1,2,\ldots$ and $0<k<1$.
Now, we show that various asymptotic formulas in \cite{WY08} can be obtained by Theorem~\ref{AT}.
Let $\{\mu^{(m)}_j\}_{j=0}^{\infty}$ denote the eigenvalues of the linearized problem
\begin{equation}\label{S1E14_0}
\begin{cases}
\e^2\psi''+(\cos u^{\pm}_m(y))\psi=-\mu\psi & \textrm{for}\ 0<y<1,\\
\psi'(0)=\psi'(1)=0.
\end{cases}
\end{equation}
Then this linearized problem can be transformed into
\[
\begin{cases}
-\phi''+\left\{-1-k^2+2k^2\sn^2(x,k)\right\}\phi=(\mu-k^2)\phi & \textrm{for}\ K(k)<x<(2m+1)K(k),\\
\phi'(K(k))=\phi'((2m+1)K(k))=0,
\end{cases}
\]
where $x:=(2my+1)K(k)$ and $\phi(x):=\psi(y)$.
Note that $\ell=1$ because $\ell(\ell+1)=2$.
In a similar argument to the Allen-Cahn equation with Neumann boundary condition we obtain
\begin{equation}\label{S1E14+}
\mu^{(m)}_j=\alpha^{(2m)}_{2j}+k^2\ \textrm{for}\ j=0,1,2,\ldots.
\end{equation}
By (\ref{S1E14+}) and Theorem~\ref{AT} we obtain the following:
\begin{corollary}\label{S1C3}
Let $\{\mu^{(m)}_j\}_{j=0}^{\infty}$ denote the eigenvalues of (\ref{S1E14_0}).
Then, every eigenvalue is simple and the following hold:\\
(i) Two eigenvalues $\mu^{(m)}_0$ and $\mu^{(m)}_m$ are given by
\[
\mu^{(m)}_0=-1+k^2,\ \mu^{(m)}_m=k^2.
\]
(ii) The other eigenvalues satisfy the following: As $k\to 1$,
\[
\mu^{(m)}_j=
\begin{cases}
-\cos^2\left(\frac{j\pi}{2m}\right)(1-k^2)+o(1-k^2) & \textrm{for}\ j\in\{1,2,\ldots,m-1\},\\
1+\frac{(j-m)^2\pi^2}{4m^2}\frac{1}{K(k)^2}+o\left(\frac{1}{K(k)^2}\right) & \textrm{for}\ j\in\{m+1,m+2,\ldots\}.
\end{cases}
\]
\end{corollary}
These formulas are the same as \cite[Theorems 2.1 and 2.3]{WY08}.
By (\ref{S1E14}) and Lemma~\ref{SAL2} we obtain the following: As $\e\to 0$,
\begin{equation}\label{S1E15}
\frac{1}{K(k)}=2m\e\ \textrm{and}\ 1-k^2=16e^{-\frac{1}{m\e}}(1+o(1)).
\end{equation}
By (\ref{S1E15}) and Corollary~\ref{S1C3} we obtain the following asymptotic formulas: As $\e\to 0$,
\begin{equation}\label{AF3}
\mu^{(m)}_j=
\begin{cases}
-16\cos^2\left(\frac{j\pi}{2m}\right)e^{-\frac{1}{m\e}}+o(e^{-\frac{1}{m\e}}) & \textrm{for}\ j\in\{0,1,\ldots,m-1\},\\
1-16e^{-\frac{1}{m\e}} +o(e^{-\frac{1}{m\e}}) & \textrm{for}\ j=m,\\
1+(j-m)^2\pi^2\e^2+o(\e^2) & \textrm{for}\ j\in\{m+1,m+2,\ldots\}.
\end{cases}
\end{equation}
These formulas are the same as \cite[Corollary 2.1]{WY08}.

As seen in derivations of (\ref{AF1}), (\ref{AF2}) and (\ref{AF3}), Theorems~\ref{AT} and \ref{BT} with eigenvalue relations lead to asymptotic formulas for all eigenvalues as $\e\to 0$.
The third main result is eigenvalue relations given in Tables~1 and 2.
Eigenvalue relations in Table 1 are proved in Section~6, but proofs of those of Table 2 are omitted.
Explicit forms of asymptotic formulas as $\e\to 0$ are omitted, since it can be calculated in the same way.
\begin{table}[htbp]
\caption{The eigenvalues of the following problems are related to $\alpha^{(n)}_j$ ($\ell=1$) and $\lambda^{(n)}_j$ ($\ell=2$) given in Theorems~\ref{AT} and \ref{BT}.
These eigenvalue relations are proved in the present paper.
In the case of a Dirichlet problem the suffix $j$ starts from $1$.
In the other cases $j$ starts from $0$.}
\begin{tabular}{|lll|}
\hline
\hfill problem\hfill{} & \hfill{solutions $(\e,u(y))$}\hfill{} & \hfill{eigenvalues}\hfill{} \\
\hline
\hline
(1) $\e^2u''+u-u^3=0$, $y\in\R/\Z$
& 
$\begin{cases}
\frac{1}{4m\sqrt{1+k^2}K(k)},\\
\pm\sqrt{\frac{2k^2}{1+k^2}}\sn(4mK(k)y,k)
\end{cases}
$ &
\begin{tabular}{l}
$\mu^{(m)}_j=\frac{\lambda^{(2m)}_{j}}{1+k^2}+1$\\
for $j=0,1,2,\ldots$
\end{tabular}
\\
\hline
(2) $\begin{cases}
\e^2u''+u-u^3=0,\ 0<y<1,\!\!\!\!\!\!\!\!\!\!\!\!\!\! \\
u'(0)=u'(1)=0
\end{cases}
$ & 
$\begin{cases}
\frac{1}{2m\sqrt{1+k^2}K(k)},\\
\pm\sqrt{\frac{2k^2}{1+k^2}}\sn((2my+1)K(k),k)\!\!\!\!\!\!\!\!\!\!
\end{cases}
$ &
\begin{tabular}{l}
$\mu^{(m)}_j=\frac{\lambda^{(2m)}_{2j}}{1+k^2}+1$\\
for $j=0,1,2,\ldots$
\end{tabular}
\\
\hline
(3) $\begin{cases}
\e^2u''+u-u^3=0,\ 0<y<1,\!\!\!\!\!\!\!\!\!\!\!\!\!\!\!\! \\
u(0)=u(1)=0
\end{cases}
$ & 
$\begin{cases}
\frac{1}{2m\sqrt{1+k^2}K(k)},\\
\pm\sqrt{\frac{2k^2}{1+k^2}}\sn(2mK(k)y,k)
\end{cases}
$ &
\begin{tabular}{l}
$\mu^{(m)}_j=\frac{\lambda^{(2m)}_{2j}}{1+k^2}+1$\\
for $j\in\N\setminus\{2m\}$,\\
$\mu^{(m)}_{2m}=\frac{\lambda^{(2m)}_{4m-1}}{1+k^2}+1$
\end{tabular}
\\
\hline
(4) $\e^2u''-u+u^3=0$, $y\in\R/\Z$ & 
$\begin{cases}
\frac{1}{4m\sqrt{2k^2-1}K(k)},\\
\pm\sqrt{\frac{2k^2}{2k^2-1}}\cn(4mK(k)y,k)
\end{cases}
$ &
\begin{tabular}{l}
$\mu^{(m)}_j=\frac{\lambda^{(2m)}_j}{2k^2-1}-1$\\
for $j=0,1,2,\ldots$
\end{tabular}
\\
\hline
(5) $\e^2u''-u+u^3=0$, $y\in\R/\Z$ & 
$
\begin{cases}
\frac{1}{2m\sqrt{2-k^2}K(k)},\\
\pm\sqrt{\frac{2}{2-k^2}}\dn(2mK(k)y,k)
\end{cases}
$ &
\begin{tabular}{l}
$\mu^{(m)}_j=\frac{\lambda^{(m)}_j}{2-k^2}-1$\\
for $j=0,1,2,\ldots$
\end{tabular}
\\
\hline
(6) $\e^2u''+\sin u=0$, $y\in\R/\Z$ &
$\begin{cases}
\frac{1}{4mK(k)},\\
\pm2\sin^{-1}\left(k\sn(4mK(k)y,k)\right)
\end{cases}
$ &
\begin{tabular}{l}
$\mu^{(m)}_j=\alpha^{(2m)}_j+k^2$\\
for $j=0,1,2,\ldots$
\end{tabular}
\\
\hline
(7) $\begin{cases}
\e^2u''+\sin u=0,\ 0<y<1,\!\!\!\!\!\!\!\!\\
u'(0)=u'(1)=0
\end{cases} $ &
$\begin{cases}
\frac{1}{2mK(k)},\\
\pm2\sin^{-1}\left(k\sn((2my+1)K(k),k)\right)\!\!\!\!\!\!\!\!\!\!\!\!
\end{cases}
$ &
\begin{tabular}{l}
$\mu^{(m)}_j=\alpha^{(2m)}_{2j}+k^2$\\
for $j=0,1,2,\ldots$
\end{tabular}
\\
\hline
(8) $\e^2u''+\sinh u=0$, $y\in\R/\Z$ &
$\begin{cases}
\frac{1}{4m\sqrt{1-k^2}K(k)},\\
\pm\left[2\log\{\dn(4mK(k)y,k)\right.\\
\ \ \left.+k\cn(4mK(k)y,k)\}-\log (1-k^2)\right]\!\!\!\!\!\!\!\!
\end{cases}
$ &
\begin{tabular}{l}
$\mu^{(m)}_j=\frac{\alpha^{(2m)}_j}{1-k^2}$\\
for $j=0,1,2,\ldots$
\end{tabular}
\\
\hline
(9) $ \begin{cases}
\e^2u''+\sinh u=0,\ |y|<1,\!\!\!\!\\
u(-1)=u(1)=0
\end{cases}
$
&
$\begin{cases}
\frac{1}{\sqrt{1-k^2}K(k)},\\
2\sinh^{-1}\left(\sqrt{\frac{k^2}{1-k^2}}\cn(K(k)y,k)\right)\!\!\!\!\!\!\!\!
\end{cases}
$ &
\begin{tabular}{l}
$\mu_j=\frac{\alpha^{(2)}_{2j-1}}{1-k^2}$\\
for $j\in \N$
\end{tabular}
\\
\hline
\hline
$\quad\begin{cases}
\e^2u''+e^u=0,\ |y|<1,\\
u(-1)=u(1)=0
\end{cases}$ &
$\begin{cases}
\frac{\cosh\tau}{\sqrt{2}\tau},\\
2\log\frac{\cosh\tau}{\cosh\tau y}
\end{cases}$ &
\\
\hline
\end{tabular}
\end{table}

The two equations $\e^2u''+\sin u=0$ ($\ell=1$) and $\e^2u''+u-u^3=0$ ($\ell=2$) became model cases.
After \cite{WY08,WY15}, the scalar field equation $\e^2u''-u+u^p=0$ with $p=3$ was studied in \cite{MTW25}.
The scalar field equation has two families of solutions which can be expressed as $\cn$- and $\dn$-functions which are in (4) and (5) in Table 1.
In \cite{MTW25} it was found that solutions of the $\dn$-function of the Neumann problem corresponded to the case $\ell=2$ and the asymptotic formula was established.
In this paper we study the cases of a $\cn$- and $\dn$-function of the periodic boundary value problem.
In \cite{AMW23} the cases of $\e^2u''+\sinh u=0$ with Dirichlet and Neumann problems were studied.
In this paper we study the case $\e^2u''+\sinh u=0$ with periodic boundary condition.
The Dirichlet problem of $\e^2u''+\sinh u=0$ is also studied.

We study the Dirichlet problem of $\e^2u''+e^u=0$ which was already considered in \cite{MW19}.
Although the eigenvalue relation does not exist, this problem can be seen as the limit case $k\to 1$ of (\ref{l=1}) in a certain sense.
Lastly, we mention the case $\ell=3$ in Subsection~6.5.
The equation (\ref{lame}) with $\ell=3$ appears in the linearization problem of $\e^2u''-u+u^2=0$.
Therefore, a counterpart of Theorem~\ref{AT} (and \ref{BT}) is required.
However, the case $\ell=3$ is difficult, and it may be a future work.
Eigenvalue relations about eight more problems are shown in Table~2.
Their proofs are omitted.

\begin{table}[htbp]
\caption{Other eigenvalue relations whose proofs are not given in the present paper.
In the case of the Dirichlet problem the suffix $j$ starts from $1$.
In the other cases $j$ starts from $0$.}
\begin{tabular}{|lll|}
\hline
\hfill problem\hfill{} & \hfill{solutions $(\e,u(y))$}\hfill{} & \hfill{eigenvalues}\hfill{} \\
\hline
\hline
$\begin{cases}
\e^2u''-u+u^3=0,\ 0<y<1,\!\!\!\!\!\!\!\!\!\!\!\!\!\! \\
u'(0)=u'(1)=0
\end{cases}
$ & 
$\begin{cases}
\frac{1}{2m\sqrt{2k^2-1}K(k)},\\
\pm\sqrt{\frac{2k^2}{2k^2-1}}\cn(2mK(k)y,k)\!\!\!\!\!\!\!\!\!\!
\end{cases}
$ &
\begin{tabular}{l}
$\mu^{(m)}_j=\frac{\lambda^{(2m)}_{2j}}{2k^2-1}-1$\\
for $j\in\{0,1,2,\ldots\}\setminus\{m\}$,\!\!\!\!\\
$\mu^{(m)}_m=\frac{\lambda^{(2m)}_{2m-1}}{2k^2-1}-1$
\end{tabular}
\\
\hline
$\begin{cases}
\e^2u''-u+u^3=0,\ 0<y<1,\!\!\!\!\!\!\!\!\!\!\!\!\!\!\!\! \\
u(0)=u(1)=0
\end{cases}
$ & 
$\begin{cases}
\frac{1}{2m\sqrt{2k^2-1}K(k)},\\
\pm\sqrt{\frac{2k^2}{2k^2-1}}\cn((2my-1)K(k),k)\!\!\!\!\!\!\!\!\!\!\!\!\!\!\!\!\!
\end{cases}
$ &
\begin{tabular}{l}
$\mu^{(m)}_j=\frac{\lambda^{(2m)}_{2j-1}}{2k^2-1}-1$\\
for $j\in\N$
\end{tabular}
\\
\hline
$\begin{cases}
\e^2u''-u+u^3=0, 0<y<1,\!\!\!\!\!\!\!\!\\
u'(0)=u'(1)=0
\end{cases}
$ & 
$\begin{cases}
\frac{1}{m\sqrt{2-k^2}K(k)},\,m=2d,\,d\in\N,\!\!\!\!\\
\pm\sqrt{\frac{2}{2-k^2}}\dn(mK(k)y,k)
\end{cases}
$ &
\begin{tabular}{l}
$\mu^{(m)}_j=\frac{\lambda^{(m)}_{2j}}{2-k^2}-1$\\
for $j\in\{0,1,2,\ldots\}\setminus\{d\}$,\!\!\!\!\!\!\!\!\\
$\mu^{(m)}_d=\frac{\lambda^{(m)}_{2d-1}}{2-k^2}-1$
\end{tabular}
\\
\hline
$\begin{cases}
\e^2u''-u+u^3=0,\ 0<y<1,\!\!\!\!\!\!\!\!\!\!\!\!\\
u'(0)=u'(1)=0
\end{cases}
$ &
$\begin{cases}
\frac{1}{m\sqrt{2-k^2}K(k)},\,m=2d-1,\,d\in\N,\!\!\!\!\!\!\!\!\!\!\!\!\\
\pm\sqrt{\frac{2}{2-k^2}}\dn(mK(k)y,k)
\end{cases}
$ &
\begin{tabular}{l}
$\mu^{(m)}_j=\frac{\lambda^{(m)}_{2j}}{2-k^2}-1$\\
for $j=0,1,2,\ldots$
\end{tabular}
\\
\hline
$
\begin{cases}
\e^2u''-u+u^3=0,\ 0<y<1,\!\!\!\!\!\!\!\!\!\!\!\!\\
u'(0)=u'(1)=0
\end{cases}
$ &
$\begin{cases}
\frac{1}{m\sqrt{2-k^2}K(k)},\\
\pm\sqrt{\frac{2}{2-k^2}}\dn((my+1)K(k),k)\!\!\!\!\!\!\!\!
\end{cases}
$ &
\begin{tabular}{l}
$\mu^{(m)}_j=\frac{\lambda^{(m)}_{2j}}{2-k^2}-1$\\
for $j=0,1,2,\ldots$
\end{tabular}
\\
\hline
$\begin{cases}
\e^2u''+\sin u=0,\ 0<y<1,\!\!\!\!\!\!\!\!\!\!\!\!\\
u(0)=u(1)=0
\end{cases} $ &
$\begin{cases}
\frac{1}{2mK(k)},\\
\pm 2\sin^{-1}\left(k\sn(2mK(k)y,k)\right)\!\!\!\!\!\!\!\!\!\!\!\!
\end{cases}
$ &
\begin{tabular}{l}
$\mu^{(m)}_j=\alpha^{(2m)}_{2j}+k^2$\\
for $j\in\N$
\end{tabular}
\\
\hline
$\begin{cases}
\e^2u''+\sinh u=0,\ 0<y<1,\!\!\!\!\!\!\!\!\!\!\!\!\\
u'(0)=u'(1)=0
\end{cases}
$ &
$\begin{cases}
\frac{1}{2m\sqrt{1-k^2}K(k)},\\
\pm\left[2\log\{\dn(2mK(k)y,k)\right.\\
\ \ +k\cn(2mK(k)y,k)\}\\
\ \ \ \ \left.-\log (1-k^2)\right]\!\!\!\!\!\!\!\!
\end{cases}
$ &
\begin{tabular}{l}
$\mu_0^{(m)}=\frac{\alpha_0^{(2m)}}{1-k^2}$,\\
$\mu^{(m)}_j=\frac{\alpha^{(2m)}_{2j-1}}{1-k^2}$\\
for $j=1,2,\ldots$
\end{tabular}
\\
\hline
$ \begin{cases}
\e^2u''+\sinh u=0,\ 0<y<1,\!\!\!\!\!\!\!\!\!\!\!\!\\
u(0)=u(1)=0
\end{cases}
$
&
$\begin{cases}
\frac{1}{2m\sqrt{1-k^2}K(k)},\\
\pm\left[2\log\{\dn((2my-1)K(k),k)\right.\!\!\!\!\!\!\!\!\!\!\\
\ \ +k\cn((2my-1)K(k),k)\}\\
\ \ \ \ \ \left.-\log (1-k^2)\right]\!\!\!\!\!\!\!\!
\end{cases}
$ &
\begin{tabular}{l}
$\mu^{(m)}_j=\frac{\alpha^{(2m)}_{2j-1}}{1-k^2}$\\
for $j\in \N$
\end{tabular}
\\
\hline
\end{tabular}
\end{table}

Let us explain technical details.
An integral representation of two independent solutions of the ODE in (\ref{lame}) is known (Proposition~\ref{S2P3}), and it is written explicitly when $\ell=1,2$.
This representation is often written in terms of Weierstrass's $\wp$ function.
In this paper we write the integral representation in terms of Jacobi's elliptic function, using a relation between a $\wp$-function and $\sn$-function (Proposition~\ref{S2L0}).
Combining the integral representation and a theory of Hill's operator, we show a multiplicity of each eigenvalue of (\ref{lame}).
In \cite{WY08,WY15} various limit formulas related to complete elliptic integrals were developed.
Using those limit formulas, we prove Theorems~\ref{AT} and \ref{BT}.

This paper consists of seven sections.
In Section 2 we recall a theory of Hill's equation.
We also collect useful properties of the Lam\'{e} equation.
In particular, integral representations of two independent solutions are given.
In Section 3 we prove a simplicity of the eigenvalues given in Theorems~\ref{AT}~(i) and \ref{BT}~(i).
In Sections 4 and 5 we prove Theorems~\ref{AT} (ii) and \ref{BT} (ii), respectively.
In Section 6 we prove the eigenvalue relations in Table 1.
We also study the Dirichlet problem $\e^2u''+e^u=0$ in details.
Section 7 is an appendix.
We recall definitions and basic properties of complete elliptic integrals $K(k)$, $E(k)$ and $\Pi(\nu,k)$ and Jacobi's elliptic functions $\sn(x,k)$, $\cn(x,k)$ and $\dn(x,k)$.
We also recall basic facts of Weierstrass's elliptic function $\wp(z)$.
We collect various limit formulas for complete elliptic integrals.

\section{Fundamental results}
\subsection{Hill's equation}
We recall a theory of Hill's operator.
Details can be found in \cite[Part I in pp.3--48]{MW66}.
Let $q(x)$ be a smooth $2K(k)$-periodic function and let $L:=-\frac{d^2}{dx^2}+q(x)$.
We consider the problem
\[
L\phi=\kappa\phi\ \textrm{for}\ x\in\R.
\]
There exists a sequence $\{\kappa_j\}_{j=0}^{\infty}$ such that
\[
-\infty=\kappa_{-1}<\kappa_0<\kappa_1\le\kappa_2<\kappa_3\le\kappa_4<\kappa_5\le\kappa_6<\kappa_7\le\cdots.
\]
If $\kappa\in (\kappa_{2m-1},\kappa_{2m})$, $m=0,1,2,\cdots$, then all nontrivial solutions are unbounded.
We call $(\kappa_{2m-1},\kappa_{2m})$ the interval of instability.
On the other hand, if $\kappa\in(\kappa_{2m},\kappa_{2m+1})$, $m=0,1,2,\cdots$, then all solutions are bounded.
We call $(\kappa_{2m},\kappa_{2m+1})$ the interval of stability.
If $\kappa=\kappa_j$ for $j\ge 0$, then there exists a periodic solution with period $2K(k)$ or $4K(k)$ which is bounded.
In this case a boundedness of a solution independent of the periodic one is as follows:
If $\kappa_{2m-1}=\kappa_{2m}$, then all solutions for $\kappa=\kappa_{2m-1}=\kappa_{2m}$ are bounded, and hence two adjacent intervals of stability $(\kappa_{2m-2},\kappa_{2m-1})$ and $(\kappa_{2m},\kappa_{2m+1})$ can combine to a single one $(\kappa_{2m-2},\kappa_{2m+1})$.
In the other case $\kappa(=\kappa_j)$ is a boundary point of an interval of stability and also an interval of instability.
Then a solution independent of a periodic one is unbounded.
Thus, we obtain the following proposition.
\begin{proposition}\label{S2P0}
There exists a subsequence $\{\tkappa_j\}_{j=0}^{\infty}$ of $\{\kappa_j\}_{j=0}^{\infty}$, which may be a finite subsequence, such that $\tkappa_0<\tkappa_1<\tkappa_2<\cdots$ and the following (i)--(iii) hold:\\
(i) The intervals of stability is $(\tkappa_0,\tkappa_1)\cup(\tkappa_2,\tkappa_3)\cup\cdots\cup(\tkappa_{2m},\tkappa_{2m+1})\cup\cdots$.
If the subsequence is finite, then the last interval is $(\tkappa_{2m},\infty)$.\\
(ii) The intervals of instability is $(-\infty,\tkappa_0)\cup (\tkappa_1,\tkappa_2)\cup\cdots\cup(\tkappa_{2m-1},\tkappa_{2m})\cup\cdots$.\\
(iii) If $\kappa=\tkappa_j$, $j\ge 0$, then a periodic (and bounded) solution exists and all solutions independent of the periodic one are unbounded.
\end{proposition}
In \cite{MW66} the interval of the instability is defined as the complement of the intervals of stability in $\R$.
In this paper we adopt a different definition of the interval of instability, which is based on Proposition~\ref{S2P0}.

\subsection{The Lam\'{e} equation on $\bbC$}
Let $\ell$ be a positive integer.
Let $\Phi(z)$, $z\in\bbC$, be a complex-valued function.
We consider the Lam\'{e} equation of the form
\begin{equation}\label{S2S2E1}
-\frac{d^2}{dz^2}\Phi+\ell(\ell+1)\wp(z;2\omega_1,2\omega_3)\Phi=\lambda\Phi,
\end{equation}
where 
\[
\omega_1=K(k),\ \ \omega_3=K(\sqrt{1-k^2})\sqrt{-1},\ \ 0<k<1
\]
and $\wp(z;2\omega_1,2\omega_3)$ denotes Weierstrass's elliptic function.
A definition and basic properties of $\wp(z)$ are summarized in Subsection~7.3.

We recall known results about (\ref{S2S2E1}).
Propositions in this subsection are valid for more general equations.
However, we restrict ourselves to the Lam\'{e} equation.
Let $h(z)$ be the product of a pair of solutions of (\ref{S2S2E1}).
Then $h(z)$ satisfies
\begin{equation}\label{S2S2E2}
\frac{d^3}{dz^3}h-4\left\{\ell(\ell+1)\wp(z)-\lambda\right\}\frac{d}{dz}h-2\ell(\ell+1)\wp'(z)h=0.
\end{equation}
\begin{proposition}[{\cite[Proposition 3.5]{T03}}]\label{S2P1}
For $\ell\ge 1$, (\ref{S2S2E2}) has a solution
\[
\Xi(z,\lambda)=c_0(\lambda)+\sum_{j=0}^{\ell-1}b_j(\lambda)\wp(z)^{\ell-j},
\]
where $c_0(\lambda)$ and $b_j(\lambda)$ are polynomials in $\lambda$, they do not have common divisors and the polynomial $c_0(\lambda)$ is monic.
Moreover, the degree of $c_0(\lambda)$ is $\ell$ and the degree of $b_j(\lambda)$ is not more than $\ell -1$.
\end{proposition}
Let
\begin{equation}\label{S2S2E3}
Q(\lambda):=\Xi(z,\lambda)^2\left\{\lambda-\ell(\ell+1)\wp(z)\right\}
+\frac{1}{2}\Xi(z,\lambda)\frac{d^2\Xi(z,\lambda)}{dz^2}-\frac{1}{4}\left(\frac{d\Xi(z,\lambda)}{dz}\right)^2.
\end{equation}
Then the RHS is independent of $z$ and it is a monic polynomial in $\lambda$ of degree $2\ell+1$.
We can construct a solution of (\ref{S2S2E1}), using $\Xi(z,\lambda)$ and $Q(\lambda)$.
\begin{proposition}[{\cite[Proposition 3.7]{T03}}]\label{S2P2}
Let $\Xi(z,\lambda)$ be given by Proposition~\ref{S2P1} and let $Q(\lambda)$ be given by (\ref{S2S2E3}).
Then
\begin{equation}\label{S2S2E4}
\Phi (z,\lambda ) = \sqrt{\Xi(z,\lambda)}\exp\int\frac{\sqrt{-Q(\lambda)}}{\Xi(\zeta,\lambda)}d\zeta
\end{equation}
is a solution of (\ref{S2S2E1}).
\end{proposition}
The same expression as (\ref{S2S2E4}) appears in \cite{WW96}.
\begin{example}\label{S2EX0}
Let $\omega_2:=-\omega_1-\omega_3$ and let
\[
e_1:=\wp(\omega_1)=\frac{2-k^2}{3}>0,\ e_2:=\wp(\omega_2)=\frac{-1+2k^2}{3},\ e_3:=\wp(\omega_3)=\frac{-1-k^2}{3}<0.
\]
(i) The case $\ell=1$,
\[
Q_1(\lambda) = (\lambda+e_1)(\lambda+e_2)(\lambda+e_3),\quad
\Xi_1(z,\lambda) = \wp(z)+\lambda.
\]
(ii) The case $\ell=2$,
\[
Q_2(\lambda) =(\lambda^2-3g_2)(\lambda-3e_1)(\lambda-3e_2)(\lambda-3e_3),\quad
\Xi_2(z,\lambda) =9\wp(z)^2+3\lambda\wp(z)+\lambda^2-\frac{9}{4}g_2,
\]
where $g_2:=-4(e_1e_2+e_2e_3+e_3e_1)=\frac{4}{3}(1-k^2+k^4)$.\\
(iii) The case $\ell=3$,
\begin{align*}
Q_3(\lambda) &=\lambda(\lambda^2+6e_1\lambda+45e_1^2-15g_2)
(\lambda^2+6e_2\lambda+45e_2^2-15g_2)(\lambda^2+6e_3\lambda+45e_3^2-15g_2),\\
\Xi_3(z,\lambda) &=225\wp(z)^3+45\lambda\wp(z)^2+6\left(\lambda^2-\frac{75}{8}g_2\right)\wp(z)+\lambda^3-15g_2\lambda-\frac{225}{4}g_3,
\end{align*}
where $g_3:=4e_1e_2e_3=\frac{4}{27}(2-k^2)(1-2k^2)(1+k^2)$.
\end{example}
The cases $\ell=1,2,3$ in Example~\ref{S2EX0} correspond to $(\ell_0,\ell_1,\ell_2,\ell_3)=(1,0,0,0)$, $(2,0,0,0)$, $(3,0,0,0)$ in \cite[Section 6]{T05}, respectively.
These formulas also can be found in \cite[Example 1 in p.107]{T06} and \cite{T07}.\\

We rewrite the function $\Xi (z, \lambda )$ as follows:
\[
\Xi (z,\lambda )=c(\lambda )+\sum_{j=0}^{\ell -1 } a_j (\lambda )\left( \frac{d}{dz} \right) ^{2j} \wp (z).
\]
Then, $c(\lambda )$ and $a_j (\lambda ) $ are polynomials in $\lambda $, and it follows from Proposition \ref{S2P1} that the degree of $c(\lambda)$ is $\ell$ and the degree of $a_j(\lambda)$ is not more than $\ell -1$. 
\begin{proposition} \cite{T04,T05}
Let $\lambda '$ be the eigenvalue satisfying $Q(\lambda ')=0$. Then there exists $p \in \{0,1\}$ such that $\Phi (z+2\omega _1,\lambda ' )=(-1)^{p} \Phi (z, \lambda ' )$, and we have
\begin{align} 
& \Phi (z+ 2\omega _1 , \lambda )=(-1)^{p } \Phi (z,\lambda ) \exp \left( -\frac{1}{2} \int_{\lambda '}^{\lambda }\frac{ 2 \omega _1 c(\mu )  -2\eta _1 a_0 (\mu ) }{\sqrt{-Q(\mu )}} d\mu \right) ,
\label{hypellint} 
\end{align}
for any $\lambda $, where $\eta _1 =\zeta (\omega _1)$ and $\zeta (x)$ is the Weierstrass zeta function.
\end{proposition}
\begin{example}
(i) The case $\ell =1$. 
The value $\lambda ' =-e_1$ satisfies $Q( \lambda ')=0 $ and $p=0$. 
The polynomials $c(\lambda )$ and $a_0 (\lambda ) $ are calculated as
\begin{align*}
& c (\lambda )= \lambda  , \quad a_0 (\lambda ) = 1.
\end{align*}
(ii) The case $\ell =2$. 
The values $\lambda ' = \pm \sqrt{3g_2}$ satisfy $Q( \lambda ')=0 $ and $p=0$. 
We have
\begin{align*}
& \textstyle c(\lambda )=\lambda ^2-\frac{3}{2}g_2, \quad a_0 (\lambda ) = 3\lambda  .
\end{align*}
(iii) The case $\ell =3$. 
The value $\lambda ' = 0$ satisfies $Q( \lambda ')=0 $ and $p=0$. 
We have
\begin{align*}
& \textstyle c(\lambda )=\lambda ^3-\frac{45}{4}g_2 \lambda -\frac{135}{4}g_3, \quad a_0 (\lambda ) = 6(\lambda ^2-\frac{15}{4}g_2).
\end{align*}
\end{example}

Set $P(\lambda ) = 2 \omega _1 c(\lambda )  -2\eta _1 a_0 (\lambda )$.
Then, the degree of $P(\lambda)$ is $\ell$.
If $\omega _1 $ and $\omega _3 /\sqrt{-1} $ are positive numbers, then every coefficient of $P(\lambda ) $ is real-valued and the polynomial $Q(\lambda ) $ has $2 \ell +1$ distinct real roots (see \cite[Proposition 3.3]{T03}).
Write
\[
Q(\lambda ) = (\lambda -\Lambda _0) ( \lambda -\Lambda _1 ) \cdots ( \lambda -\Lambda _{2\ell } ),
\]
where $ \Lambda _0 < \Lambda _1 < \dots < \Lambda _{2\ell }$.
It follows from (\ref{hypellint}) that 
\[
\exp \left( -\frac{1}{2}  \int _{\Lambda _{j}} ^{ \Lambda _{j+1} } \frac{P(\lambda )}{\sqrt{-Q(\lambda )}} d \lambda \right) \in \{ 1 , -1 \} 
\]
for $j=0,1, \dots , 2\ell -1$.
Hence there exists an integer $N_j$ such that
\begin{equation}
\int _{\Lambda _{j}} ^{ \Lambda _{j+1} } \frac{P(\lambda )}{\sqrt{-Q(\lambda )}} d \lambda = 2 \pi \sqrt {-1} N_j .
\label{hypintinteger}
\end{equation}
\begin{proposition}
Assume that $\omega _1 $ and $\omega _3 /\sqrt{-1} $ are positive numbers.\\
(i) We have
\begin{equation}
 \int _{\Lambda _{2j-1}} ^{ \Lambda _{2j} } \frac{P(\lambda )}{\sqrt{-Q(\lambda )}} d \lambda =0 , \; j=1, \dots ,\ell .
\label{hypellint=0} 
\end{equation}
(ii) The polynomial $P(\lambda ) $ has $\ell $ distinct real roots $\Lambda ^{(P)}_1, \dots , \Lambda ^{(P)}_{\ell }$ which satisfies $\Lambda _{2j-1} < \Lambda ^{(P)}_j < \Lambda _{2j}$ for $j=1, \dots , \ell $.
\end{proposition}
\begin{proof}
If $\Lambda _{2j-1} < \lambda < \Lambda _{2j} $, then $-Q(\lambda ) >0 $ and the integrand $P(\lambda )/\sqrt{-Q(\lambda )} $ is real-valued.
Hence the integral in the left-hand side of (\ref{hypellint=0}) is real-valued for each $j=1, \dots ,\ell $.
By combining with (\ref{hypintinteger}), we obtain (i).

If the polynomial $P(\lambda ) $ does not have zero on the interval $(\Lambda _{2j-1} , \Lambda _{2j} )$ for some $j$, then the sign of the value $P(\lambda )/\sqrt{-Q(\lambda )} $ is constant.
Thus the integral in the left-hand side of (\ref{hypellint=0}) is non-zero, which contradicts to (i).
Hence, the polynomial $P(\lambda ) $ has a zero on the interval $(\Lambda _{2j-1} , \Lambda _{2j} )$ for any $j=1, \dots ,\ell $.
Since the degree of the $P(\lambda ) $ is $\ell $, we obtain the proposition.
\end{proof}
\subsection{The Lam\'{e} equation on $\R$}
The function $\wp(x)$ is a complex-valued function.
However, it is known that if $z=x+\omega_3$ and $x\in\R$, then $\wp(z)=\wp(x+\omega_3)$ is a real-valued smooth function on $\R$.
Therefore, we define
\[
\twp(x):=\wp(x+\omega_3;2\omega_1,2\omega_3).
\]
Then, $\twp(x)$ is related to Jacobi's elliptic function as follows:
\begin{proposition}\label{S2L0}
Let $0<k<1$. Then,
\begin{equation}\label{SAL6E1}
\twp(x)=e_3+k^2\sn^2(x,k)\ \textrm{for}\ x\in\R.
\end{equation}
Therefore, for $x\in\R$, $e_3\le \twp(x)\le e_2$,
\end{proposition}
See \cite[Eq.(6.9.11) in p.163]{L89} for (\ref{SAL6E1}).
This relation is crucial in this paper.
Let $z=x+\omega_3$.
Then, the problem (\ref{S2S2E1}) for $x\in\R$ becomes
\begin{equation}\label{lame2}
-\phi''+\ell(\ell+1)\left(e_3+k^2\sn^2x\right)\phi=\lambda\phi
\ \textrm{for}\ x\in\R.
\end{equation}
When $\lambda\in\R$, $\Xi(x+\omega_3,\lambda)$ can be chosen as a real-valued function.
In that case $Q(\lambda)$ is also a real number.
Hereafter, we define $\tXi(x,\lambda):=\Xi(x+\omega_3,\lambda)$ for $x\in\R$.
Since $z=x+\omega_3$, by (\ref{S2S2E3}) we can easily check that the same $Q(\lambda)$ as \eqref{S2S2E3} satisfies
\begin{equation}\label{S2S2E5}
Q(\lambda)=\tXi(x,\lambda)^2\left\{\lambda-\ell(\ell+1)\twp(x)\right\}
+\frac{1}{2}\tXi(x,\lambda)\frac{d^2\tXi(x,\lambda)}{dx^2}-\frac{1}{4}\left(\frac{d\tXi(x,\lambda)}{dx}\right)^2.
\end{equation}

Let $f_1 (x)$ and $f_2(x)$ be a basis of analytic solutions to the differential equation 
\begin{equation}\label{lame2A}
-\phi''+\ell(\ell+1)\left(e_3+k^2\sn^2x\right)\phi=\lambda\phi
\end{equation}
about $x=0$.
Since the function $e_3 + k^2\sn^2x$ is analytic in the domain $D = \{ x\in {\mathbb C} | |\Im x | < |\Im \omega _3 | \}$, the functions $f_1(x)$ and $f_2(x)$ are continued analytically on the domain $D$.
It follows from the periodicity that the functions $f_1 (x +2\omega _1) $ and $f_2 (x +2\omega _1) $ also satisfy the differential equation (\ref{lame2A}).
Since $f_1 (x)$ and $f_2(x)$ are a basis of solutions, there exist $a,b,c,d \in {\mathbb C}$ such that
\begin{equation*}
f_1 (x +2\omega _1) = a f_1 (x) + c f_2(x), \; f_2 (x +2\omega _1) = b f_1 (x) + d f_2(x).
\end{equation*}
Then the values $a+d$ and $ad-bc $ do not depend on the choice of the basis $f_1 (x)$ and $f_2(x)$, and it is shown that $ad-bc =1$.
Set 
\begin{equation*}
\Delta (\lambda ) = a+d.
\end{equation*}
If $ \Delta (\lambda ) >2$ or $ \Delta (\lambda ) <-2$, then any nonzero solutions are not bounded.
If $ -2< \Delta (\lambda ) <2$, then all solutions are bounded.
If $Q(\lambda) \neq 0 $ and $ - 2 \leq  \Delta (\lambda ) \leq 2$, then all solutions are bounded.
It follows from (\ref{hypellint}) that 
\begin{align*}
& \Delta (\lambda ) = \pm \Bigl\{ \exp \Bigl( -\frac{1}{2} \int_{\lambda '}^{\lambda }\frac{ P (\mu ) }{\sqrt{-Q(\mu )}} d\mu  \Bigr) + \exp \Bigl( \frac{1}{2} \int_{\lambda '}^{\lambda }\frac{ P (\mu ) }{\sqrt{-Q(\mu )}} d\mu  \Bigr) \Bigr\} .
\end{align*}

Even or odd periodic solutions of \eqref{S2S2E1} with period $2K(k)$ or $4K(k)$ are called the Lam\'{e} function.
\begin{proposition}\label{S2P5A}
The following (i)--(iii) hold:\\
(i) If $Q(\lambda)>0$, then all solutions of \eqref{lame2} are bounded.\\
(ii) If $Q(\lambda)<0$, then all nontrivial solutions of \eqref{lame2} are unbounded.\\
(iii) If $Q(\lambda)=0$, then \eqref{lame2} has a periodic (and bounded) solution, which is the Lam\'{e} function, and all solutions independent of this solution are unbounded.
\end{proposition}
Proposition~\ref{S2P5A} seems to be known for experts.
However, the authors could not find a proof in literature.
Therefore, we show a proof.
\begin{proof}
(i) If $\lambda \in {\mathbb R}$ and $Q(\lambda)>0 $, then $\lambda > \Lambda _{2 \ell}$ or there exists $j \in \{ 0, \dots , \ell -1 \}$ such that $\Lambda _{2 j } < \lambda < \Lambda _{2 j +1 } $.
In the case $\lambda > \Lambda _{2 \ell} $, we set $j=\ell $.
It follows from (\ref{hypellint}) that 
\begin{align*} 
& \Delta (\lambda ) =\pm \Bigl\{ \exp \Bigl( -\frac{1}{2} \int_{\Lambda _{2j }}^{\lambda }\frac{ P (\mu ) }{\sqrt{-Q(\mu )}} d\mu  \Bigr) + \exp \Bigl( \frac{1}{2} \int_{\Lambda _{2j}}^{\lambda }\frac{ P (\mu ) }{\sqrt{-Q(\mu )}} d\mu  \Bigr) \Bigr\} .
\end{align*}
Since the integrand $P(\mu )/\sqrt{-Q(\mu  )} $ is pure-imaginary for $\Lambda _{2j } <\mu   < \lambda $, we have $ - 2 \leq  \Delta (\lambda ) \leq 2 $.
Hence, all solutions are bounded.\\
(ii)  If $\lambda \in {\mathbb R}$ and $Q(\lambda)<0$, then $\lambda < \Lambda _{0}$ or there exists $j \in \{ 1, \dots , \ell \}$ such that $\Lambda _{2 j -1 } < \lambda < \Lambda _{2 j  } $.
In the case $\lambda < \Lambda _{0} $, we set $j=0 $.
Assume that $\Lambda _{2 j -1 } < \lambda \leq \Lambda _{j  }^{(P)} $
It follows from (\ref{hypellint}) that 
\begin{align*} 
& \Delta (\lambda ) =\pm \Bigl\{ \exp \Bigl( -\frac{1}{2} \int_{\Lambda _{2j-1 }}^{\lambda }\frac{ P (\mu ) }{\sqrt{-Q(\mu )}} d\mu  \Bigr) + \exp \Bigl( \frac{1}{2} \int_{\Lambda _{2j -1}}^{\lambda }\frac{ P (\mu ) }{\sqrt{-Q(\mu )}} d\mu  \Bigr) \Bigr\} .
\end{align*}
Since the integrand $P(\mu )/\sqrt{-Q(\mu  )} $ is real and non-zero for $\Lambda _{2j-1 } <\mu   < \lambda $, we have $\Delta (\lambda ) <-2 $ or  $\Delta (\lambda ) > 2 $.
If $\Lambda _{j  }^{(P)} < \lambda <  \Lambda _{2 j }$ or $\lambda < \Lambda _{0} $, then
\begin{align*} 
& \Delta (\lambda ) =\pm \Bigl\{ \exp \Bigl( -\frac{1}{2} \int^{\Lambda _{2j}}_{\lambda }\frac{ P (\mu ) }{\sqrt{-Q(\mu )}} d\mu  \Bigr) + \exp \Bigl( \frac{1}{2} \int^{\Lambda _{2j }}_{\lambda }\frac{ P (\mu ) }{\sqrt{-Q(\mu )}} d\mu  \Bigr) \Bigr\} ,
\end{align*}
the integrand $P(\mu )/\sqrt{-Q(\mu  )} $ is real and non-zero, and we have $\Delta (\lambda ) <-2 $ or  $\Delta (\lambda ) > 2 $.
Therefore, any nonzero solutions are not bounded.\\
(iii) If $Q(\lambda)=0$, then the corresponding Lam\'{e} function is a solution.
Since the degree of $Q(\lambda)$ is $2\ell+1$ and $Q(\lambda)$ has $2\ell+1$ different roots, each root is simple, and hence $\lambda$ is a boundary point of $\{\lambda|\ Q(\lambda)>0\}$ and $\{\lambda|\ Q(\lambda)<0\}$.
Because of (i) and (ii), $\lambda$ is a boundary point of the intervals of stability and also the intervals of instability.
By Proposition~\ref{S2P0} we see that all solutions independent of the Lam\'{e} function are unbounded.
\end{proof}

If $\phi(x)$ is an eigenfunction of (\ref{lame}), then $\phi(x)$ can be regarded as a bounded periodic smooth function on $\R$, and hence $\phi(x)$ is a bounded eigenfunction of (\ref{lame2}).
Thus, we obtain the following:
\begin{proposition}\label{S3P5}
All eigenvalues of (\ref{lame}) are on $\{\lambda\in\R;\ Q(\lambda)\ge 0\}$.
\end{proposition}
In the case of a Dirichlet (resp.~Neumann) problem
\[
\begin{cases}
-\phi''+\ell(\ell+1)\left(e_3+k^2\sn^2x\right)\phi=\lambda\phi & \textrm{for}\ 0<x<2K,\\
\phi(0)=\phi(2K)=0\ \textrm{(resp. $\phi'(0)=\phi'(2K)=0$)}
\end{cases}
\]
an eigenfunction $\phi(x)$ can be extended as a bounded periodic smooth function on $\R$ by using odd reflection (resp.~even reflection).
Therefore, Proposition~\ref{S3P5} holds for both Dirichlet and Neumann problems.

We study the case $Q(\lambda)=0$.
In this case (\ref{lame2}) has a periodic solution with period $2K(k)$ or $4K(k)$ called the Lam\'{e} function.
The Lam\'{e} function can be expressed as a polynomial of $\sn x$, $\cn x$ and $\dn x$.
The following are examples of the Lam\'{e} function:
\begin{example}\label{S2EX1}
(i) The case $\ell=1$,
\[
\Lambda_0=-e_1,\ \phi(x)=\dn x,\qquad
\Lambda_1=-e_2,\ \phi(x)=\cn x,\qquad
\Lambda_2=-e_3,\ \phi(x)=\sn x.
\]
(ii) The case $\ell=2$,
\[
\Lambda_0=-\sqrt{3g_2},\ \phi(x)=1+k^2+\sqrt{1-k^2+k^4}-3k^2\sn^2x
\]
\[
\Lambda_1=3e_3,\ \phi(x)=\dn x\cn x,\qquad
\Lambda_2=3e_2,\ \phi(x)=\dn x\sn x,\qquad
\Lambda_3=3e_1,\ \phi(x)=\sn x\cn x
\]
\[
\Lambda_4=\sqrt{3g_2},\ \phi(x)=1+k^2-\sqrt{1-k^2+k^4}-3k^2\sn^2x
\]
Here,
\[
\sqrt{3g_2}=2\sqrt{1-k^2+k^4},\ \ 3e_3=-1-k^2,\ \ 3e_2=-1+2k^2,\ \ 3e_1=2-k^2.
\]
\end{example}
The above examples can be found in \cite[p.~205]{A64}.

Next we study the case $Q(\lambda)>0$.
\begin{proposition}\label{S2L1}
If $Q(\lambda)>0$, then $\tXi(x,\lambda)$ does not vanish on $x\in\R$.
\end{proposition}
\begin{proof}
Suppose that $\tXi(x_0,\lambda)=0$.
By (\ref{S2S2E5}) we have
\[
0<Q(\lambda)=-\frac{1}{4}\left(\left.\frac{d\tXi(x,\lambda)}{dx}\right|_{x=x_0}\right)^2\le 0,
\]
which is a contradiction.
\end{proof}
It follows from Proposition~\ref{S2L1} that if $Q(\lambda)>0$, then $\tXi(x,\lambda)$ does not vanish or change sign.
By Proposition~\ref{S2P2} we can obtain two real-valued solutions defined for all $x\in\R$.
\begin{proposition}\label{S2P3}
Let $\lambda$ be such that $Q(\lambda)>0$.
The following $\phi^e$ and $\phi^o$ are two independent solutions of (\ref{lame2}) which are real-valued:
\[
\phi^e(x)=\sqrt{|\tXi(x,\lambda)|}\cos\left(\int_0^x\frac{\sqrt{Q(\lambda)}}{|\tXi(s,\lambda)|}ds\right)\ \textrm{and}\ 
\phi^o(x)=\sqrt{|\tXi(x,\lambda)|}\sin\left(\int_0^x\frac{\sqrt{Q(\lambda)}}{|\tXi(s,\lambda)|}ds\right).
\]
\end{proposition}
When we consider (\ref{lame}), {\it the phase function} $\int_0^x\frac{\sqrt{Q(\lambda)}}{|\tXi(s,\lambda)|}ds$ is important in checking the periodic boundary condition.
In Sections~4 and 5 we study the phase function in detail.

\subsection{The Lam\'{e} equation on a circle}
We consider (\ref{lame}) as an eigenvalue problem.
\begin{proposition}\label{S2P6}
The following (i) and (ii) hold:\\
(i) If $\lambda$ is an eigenvalue and $Q(\lambda)=0$, then $\lambda$ is a simple eigenvalue and an eigenfunction is the Lam\'{e} function.\\
(ii) The other eigenvalues satisfy $Q(\lambda)>0$ and have multiplicity $2$.
Moreover, $\phi^e$ and $\phi^o$ defined in Proposition~\ref{S2P3} are two independent eigenfunctions.
\end{proposition}
\begin{proof}
(i) Because of Proposition~\ref{S2P5A}, all solutions independent of the Lam\'{e} function are unbounded on $\R$.
Hence, the corresponding eigenfunction should be the Lam\'{e} function and the multiplicity of $\lambda$ is $1$.\\
(ii) All eigenvalues other than (i) satisfy $Q(\lambda)>0$, because of Proposition~\ref{S3P5}.
It follows from Proposition~\ref{S2P3} that $\phi^e$ and $\phi^o$ are two independent eigenfunctions which have to be $2nK(k)$-periodic, and hence the multiplicity is at least $2$.
Since the equation of (\ref{lame}) is an ODE of the second order, the multiplicity is at most $2$.
Thus, the multiplicity is $2$.
\end{proof}

\section{Simple eigenvalues}
In order to prove the simplicity of special eigenvalues we consider the following problem on $\R$:
\begin{equation}\label{SSE1}
-\phi''+\left(-1-k^2+2k^2\sn^2x\right)\phi=\alpha\phi\ \textrm{for}\ x\in\R.
\end{equation}
\begin{proof}[Proof of Theorem~\ref{AT}~(i)]
By Example~\ref{S2EX1} we see that the following three pairs of $(\alpha,\phi(x))$ satisfy (\ref{SSE1}):
\[
(-1,\dn x),\ (-k^2,\cn x),\ (0,\sn x).
\]
It is obvious that $\dn x$ is a positive function in $X^{(n)}_k$.
Thus, $-1$ is the first eigenvalue and hence the eigenvalue $-1$ is simple.

We consider the case where $n$ is even.
Then, it is well known that the two pairs $(-k^2,\cn x)$ and $(0,\sn x)$ satisfy (\ref{l=1}).
Hence, they are eigenpairs.
We see in the proof of Theorem~\ref{AT}~(ii) in Section~4 that (\ref{l=1}) has
$n-1$ eigenvalues on $\{\alpha<-k^2\}$.
Note that $2[\frac{n-1}{2}]+1=n-1$ if $n$ is even.
Thus, $-k^2$ is the $n$-th eigenvalue, and hence $\alpha_{n-1}=-k^2$.
Since $\cn x$ and $\sn x$ have the same zero number on $X^{(n)}_k$ and $-k^2<0$, it follows from a Sturm-Liouville theory that $0$ is the eigenvalue next to $\alpha_{n-1}$.
Thus, $\alpha_n=0$.
It immediately follows from Proposition~\ref{S2P6} that $\alpha_{n-1}$ and $\alpha_n$ are simple eigenvalues.

We consider the case where $n$ is odd.
This case is not mentioned in Theorem~\ref{AT}.
The functions $\cn x$ and $\sn x$ are $4K(k)$-periodic and $2nK(k)$ is not divisible by $4K(k)$.
They are not solutions of (\ref{l=1}).
Therefore, neither $-k^2$ nor $0$ is an eigenvalue.
The proof is complete.
\end{proof}

We consider the following problem on $\R$:
\begin{equation}\label{SSE2}
-\phi''+\left(-2-2k^2+6k^2\sn^2x\right)\phi=\lambda\phi\ \textrm{for}\ x\in\R.
\end{equation}
\begin{proof}[Proof of Theorem~\ref{BT}~(i)]
By Example~\ref{S2EX1}~(ii) we see that five pairs of $(\lambda,\phi(x))$ satisfy (\ref{SSE2}).
We easily check that $1+k^2+\sqrt{1-k^2+k^4}-3k^2\sn^2x$ is positive for $x\in X^{(n)}_k$.
Thus, $-2\sqrt{1-k^2+k^4}$ is the first eigenvalue, {\it i.e.,} $\lambda_0=-2\sqrt{1-k^2+k^4}$.

We consider the case where $n$ is even.
Using the same argument as in the proof of Theorem~\ref{AT}~(i), we can check that $-1-k^2$ is the $n$-th eigenvalue and $-1+2k^2$ is the $n+1$-th eigenvalue, {\it i.e.,} $\lambda_{n-1}=-1-k^2$ and $\lambda_n=-1+2k^2$.
Note that neither $-1-k^2$ nor $-1+2k^2$ is an eigenvalue for odd $n$, since both $\cn x\dn x$ and $\sn x\dn x$ are $4K(k)$-periodic functions and $2nK(k)$ is not divisible by $4K(k)$.

Next we show that $\lambda_{2n-1}=2-k^2$ and $\lambda_{2n}=2\sqrt{1-k^2+k^4}$.
By proofs of Theorem~\ref{BT} (ii) below we see that (\ref{l=2}) has $2n-1$ eigenvalue on $\{\lambda<2-k^2\}$ whenever $n$ is odd or even.
Thus, $2-k^2$ is the $2n$-th eigenvalue, {\it i.e.,} $\lambda_{2n-1}=2-k^2$.
We can easily check that $\sn x\cn x$ and $1+k^2-\sqrt{1-k^2+k^4}-3k^2\sn^2x$ have the same zero number on $X^{(n)}_k$.
Thus, $2\sqrt{1-k^2+k^4}$ is the eigenvalue next to $\lambda_{2n-1}$, {\it i.e.,} $\lambda_{2n}=2\sqrt{1-k^2+k^4}$.
It follows from Proposition~\ref{S2P6} that all eigenvalues associated with the Lam\'{e} functions are simple.
The proof is complete.
\end{proof}

\section{Proof of Theorem~\ref{AT}}
We consider the case $\ell=1$.
In this case it is convenient to study the following form:
\begin{equation}\label{AE0}
-\phi''+\left(-1-k^2+2k^2\sn^2x\right)\phi=\alpha\phi\ \textrm{for}\ x\in X^{(n)}_k,
\end{equation}
where $\alpha$ is a new spectral parameter defined by
\[
\alpha=\lambda+e_3.
\]
The equation (\ref{AE0}) is equivalent to (\ref{lame}) with $\ell=1$.

By Example~\ref{S2EX0}~(i) we have
\begin{align*}
Q_1(\lambda)=(\lambda+e_1)(\lambda+e_2)(\lambda+e_3)=\alpha(\alpha+1)(\alpha+k^2),\\
\tXi_1(x,\alpha):=\Xi_1(x+\omega_3,\lambda)=\wp(x+\omega_3)+\lambda=\alpha+k^2\sn^2x.
\end{align*}
Then, $Q_1(\lambda)>0$ is equivalent to
\[
\alpha\in \sigma_1:=(-1,-k^2)\cup (0,\infty).
\]
We find eigenvalues on $\sigma_1$.
Proposition~\ref{S2L1} guarantees that $\tXi_1(x,\alpha)$ does not vanish for $\alpha\in\sigma_1$.
It follows from Proposition~\ref{S2P3} that the following $\phi^e$ and $\phi^o$ are two independent solutions of (\ref{SSE1})
\begin{equation}\label{ATE03}
\phi^e(x):=\sqrt{|\alpha+k^2\sn^2x|}\cos\left(\Theta(x,\alpha,k)\right)\ \textrm{and}\ 
\phi^o(x):=\sqrt{|\alpha+k^2\sn^2x|}\sin\left(\Theta(x,\alpha,k)\right),
\end{equation}
where
\[
\Theta(x,\alpha,k):=\int_0^x\frac{\sqrt{\alpha(\alpha+1)(\alpha+k^2)}}{|\alpha+k^2\sn^2s|}ds.
\]
We define
\[
\calM(\alpha,k):=\int_0^{K(k)}\frac{\sqrt{\alpha(\alpha+1)(\alpha+k^2)}}{\alpha+k^2\sn^2s}ds
\]
and
\[
\calA(\alpha,k):=|\calM(\alpha,k)|.
\]
Since the integrand of $\Theta$ is $2K(k)$-periodic, we see that $\Theta(2nK(k),\alpha,k)=2n\calA(\alpha,k)$.
Therefore, $\phi^e$ and $\phi^o$ are solutions of (\ref{AE0}) if and only if
\begin{equation}\label{ATE04}
2n\calA(\alpha,k)=2\pi j\ \textrm{for a nonnegative integer}\ j.
\end{equation}
In this case $\alpha$ is an eigenvalue of (\ref{AE0}) and the multiplicity is $2$.
In this section we study $\calA(\alpha,k)$ to solve (\ref{ATE04}).
\begin{lemma}\label{AL1}
For each fixed $k\in (0,1)$, the function $\calA(\alpha,k)$ is continuous for $\alpha\in\sigma_1$.
\end{lemma}
Lemma~\ref{AL1} is obvious.
The proof is omitted.
\begin{lemma}\label{AL2}
The following hold:\\
(i) $\lim_{\alpha\to -1^+}\calA(\alpha,k)=0$.\\
(ii) $\lim_{\alpha\to (-k^2)^-}\calA(\alpha,k)=\frac{\pi}{2}$.\\
(iii) $\lim_{\alpha\to 0^+}\calA(\alpha,k)=\frac{\pi}{2}$.\\
(iv) $\lim_{\alpha\to\infty}\calA(\alpha,k)=\infty$.
\end{lemma}
\begin{proof}
The assertion (i), (ii), (iii) and (iv) follow from Lemma~\ref{SAL7}~(i), (ii), (iii) and (iv), respectively.
\end{proof}

\begin{lemma}\label{AL3}
For each fixed $k\in (0,1)$, the function $\calA(\alpha,k)$ is increasing for $\alpha\in\sigma_1$.
\end{lemma}
\begin{proof}
Let $k\in (0,1)$ be fixed.
Let $\theta(\alpha):=\calA(\alpha,k)$ and $\phi:=\phi^e$ for simplicity.
The function $\phi(x)$ satisfies
\[
\begin{cases}
\phi''+\left(\alpha+1+k^2-2k^2\sn^2x\right)\phi=0, & 0<x<2nK(k),\\
\phi(0)>0,\ \phi'(0)=0
\end{cases}
\]
Since $\phi$ satisfies a Sturm-Liouville equation, we see that if $\alpha$ increases, then by Pr\"ufer transformation $\phi(x)$ oscillates more rapidly.
Hence, $(\phi(2nK(k)),\phi'(2nK(k)))$ rotates in the clockwise direction around the origin as $\alpha$ increases.
Then, $\theta(\alpha)$ is an increasing function on each connected component of $\sigma_1$.
On the other hand, $\theta(\alpha)$ is defined on $(-1,-k^2)\cup (0,\infty)$.
Because of Lemma~\ref{AL2} (ii) and (iii),
\[
\theta(\alpha_1)<\lim_{\alpha\to -(k^2)^-}\theta(\alpha)=\frac{\pi}{2}=\lim_{\alpha\to 0^+}\theta(\alpha)<\theta(\alpha_2)\ \textrm{for $\alpha_1\in (-1,-k^2)$ and $\alpha_2\in (0,\infty)$}.
\]
This indicates that $\theta(\alpha)$ is an increasing function on the whole set of $\sigma_1$.
\end{proof}

\begin{proof}[Proof of Theorem~\ref{AT}~(ii)]
Let $\theta(\alpha):=\calA(\alpha,k)$.
Because of Lemmas~\ref{AL1}--\ref{AL3}, the continuous function $\theta(\alpha)$ is increasing in $\alpha\in (-1,-k^2)$, $\lim_{\alpha\to -1}\theta(\alpha)=0$ and $\lim_{\alpha\to -k^2}\theta(\alpha)=\pi/2$.
Therefore, (\ref{ATE04}) has a unique solution for each $j\in\{1,2,\ldots,[\frac{n-1}{2}]\}$.
Each solution gives rise an eigenvalue with multiplicity $2$, and an associated eigenfunction has $2j$ zeros in $X^{(n)}_k$.
Hence this eigenvalue is $\alpha_{2j-1}=\alpha_{2j}$.

First, we consider the case $\alpha^{(n)}_{2j-1}(=\alpha^{(n)}_{2j})$ for $j\in\{1,2,\ldots,[\frac{n-1}{2}]\}$.
Let $\talpha=\alpha^{(n)}_{2j-1}=\alpha^{(n)}_{2j}$ for simplicity. Then,
\begin{equation}\label{ATE1}
\calA(\talpha,k)=\frac{j\pi}{n}.
\end{equation}
Lemmas~\ref{AL2} and \ref{AL3} indicate that a solution $\talpha$ of (\ref{ATE1}) is unique and $-1<\talpha<-k^2$.
Hence,
\[
0<\frac{-\talpha-k^2}{1-k^2}<1.
\]
Letting $k\to 1$, we have a convergent subsequence of $\talpha$ which is still denoted by $\talpha$. Then, 
\begin{equation}\label{ATE2}
\textrm{there exists $\alpha^*\in[0,1]$ such that}\ \lim_{k\to 1}\frac{-\talpha-k^2}{1-k^2}=\alpha^*.
\end{equation}
By Lemma~\ref{SAL11} we have
\[
\left(\frac{j\pi}{n}=\right)\calA(\talpha,k)\to\frac{\pi}{2}-\tan^{-1}\sqrt{\frac{\alpha^*}{1-\alpha^*}}\ \textrm{as}\ k\to 1.
\]
Solving $\tan^{-1}\sqrt{\frac{\alpha^*}{1-\alpha^*}}=\frac{\pi}{2}-\frac{j\pi}{n}$ with respect to $\alpha^*$, we have
\[
\alpha^*=1-\sin^2\left(\frac{j\pi}{n}\right).
\]
Note that the limit $\alpha^*$ is unique.
By the limit in (\ref{ATE2}) we have
\[
(\alpha^{(n)}_{2j-1}=\alpha^{(n)}_{2j}=)\,\talpha=-1+\left(\sin^2\left(\frac{j\pi}{n}\right)+o(1)\right)(1-k^2)\ \textrm{as}\ k\to 1.
\]

Second, we consider the case $\alpha^{(n)}_{2j-1}(=\alpha^{(n)}_{2j})$ for $j\in\{[\frac{n+2}{2}],[\frac{n+2}{2}]+1,\ldots\}$.
Because of Lemmas~\ref{AL2} and \ref{AL3}, the continuous function $\theta(\alpha)$ is increasing in $\alpha\in (0,\infty)$, $\lim_{\alpha\to 0}\theta(\alpha)=\pi/2$ and $\lim_{\alpha\to\infty}\theta(\alpha)=\infty$.
Therefore, (\ref{ATE04}) has a unique solution for each $j\in\{[\frac{n+2}{2}],[\frac{n+2}{2}]+1,\ldots\}$.
We see that the solution gives rise an eigenvalue with multiplicity $2$ which is denoted by $\alpha^{(n)}_{2j-1}=\alpha^{(n)}_{2j}$.

Let $\talpha:=\alpha^{(n)}_{2j-1}=\alpha^{(n)}_{2j}$ for simplicity.
Then,
\[
\frac{j\pi}{n}=\calA(\talpha,k)\ge \int_0^{K(k)}\frac{\sqrt{\talpha(\talpha+k^2)(\talpha+k^2)}}{\talpha+k^2}ds
=\sqrt{\talpha}K(k).
\]
Therefore, $\sqrt{\talpha}\le\frac{j\pi}{nK(k)}$.
We define
\begin{equation}\label{ATE2+}
\halpha:=\talpha K(k)^2.
\end{equation}
Then, $0\le\sqrt{\halpha}\le\frac{j\pi}{n}$.
Letting $k\to 1$, we have a convergent subsequence of $\halpha$ which is still denoted by $\halpha$. Then,
\begin{equation}\label{ATE3}
\textrm{there exists $\halpha^*\in \Big[0,\left(\frac{j\pi}{n}\right)^2\Big]$ such that $\halpha\to\halpha^*$.}
\end{equation}
We define
\[
J(\nu,k):=\int_0^{K(k)}\frac{\sqrt{\nu+1}ds}{1+\nu\sn^2s}-\frac{1}{\sqrt{\nu+1}}K(k).
\]
Let $\nu=\frac{k^2}{\talpha}$. Then,
\begin{equation}\label{ATE4}
\sqrt{\talpha+1}J\left(\frac{k^2}{\talpha},k\right)=\int_0^{K(k)}\frac{\sqrt{\talpha(\talpha+1)(\talpha+k^2)}}{|\talpha+k^2\sn^2s|}ds-\sqrt{\frac{\talpha(\talpha+1)}{\talpha+k^2}}K(k).
\end{equation}
Since $\talpha\to 0$ as $k\to 1$, we see that $\frac{k^2}{\talpha}\to\infty$ as $k\to 1$.
By Lemma~\ref{SAL10} we have
\begin{equation}\label{ATE5}
\sqrt{\talpha+1}J\left(\frac{k^2}{\talpha},k\right)\to\frac{\pi}{2}\ \textrm{as}\ k\to 1.
\end{equation}
Putting $\talpha=\frac{\halpha}{K(k)^2}$ into the last term of (\ref{ATE4}), we have
\begin{equation}\label{ATE6}
\sqrt{\frac{\talpha(\talpha+1)}{\talpha+k^2}}K(k)=\sqrt{\frac{\halpha\left(\frac{\halpha}{K(k)^2}+1\right)}{\frac{\halpha}{K(k)^2}+k^2}}\to\sqrt{\halpha^*}\ \textrm{as}\ k\to 1.
\end{equation}
Letting $k\to 1$, by (\ref{ATE4}), (\ref{ATE5}) and (\ref{ATE6}) we have
\[
\frac{\pi}{2}=\frac{j\pi}{n}-\sqrt{\halpha^*},
\]
and hence
\[
\halpha^*=\frac{(2j-n)^2\pi^2}{4n^2}.
\]
By (\ref{ATE2+}) and (\ref{ATE3}) we have
\[
(\alpha^{(n)}_{2j-1}=\alpha^{(n)}_{2j}=)\,\talpha=\frac{(2j-n)^2\pi^2}{4n^2}\frac{1}{K(k)^2}+o\left(\frac{1}{K(k)^2}\right)\ \textrm{as}\ k\to 1.
\]
The set $\{\alpha^{(n)}_j\}_{j=0}^{\infty}$ consists of all the eigenvalues, since we have examined all $\alpha\in{\rm closure}(\sigma_1)$ in proofs of Theorem~\ref{AT}~(i) and (ii).
Every eigenvalue in Theorem~\ref{AT}~(ii) has multiplicity $2$, since $\phi^e$ and $\phi^o$ are solutions of (\ref{AE0}).
The proof is complete.
\end{proof}

\section{Proof of Theorem~\ref{BT}}
We consider the case $\ell=2$, {\it i.e.,}
\begin{equation}\label{AE1}
-\phi''+\left(-2-2k^2+6k^2\sn^2x\right)\phi=\lambda\phi\ \textrm{for}\ x\in X^{(n)}_k,
\end{equation}
which is equivalent to (\ref{lame}) with $\ell=2$.
Let us consider the problem (\ref{SSE2}).
Let 
\[
\lambda_-:=-2\sqrt{1-k^2+k^4}\ \textrm{and}\ \lambda_+:=2\sqrt{1-k^2+k^4}.
\]
Since $3g_2=4(1-k^2+k^4)$, by Example~\ref{S2EX0} (ii) we have
\begin{align*}
Q_2(\lambda)&=(\lambda-\lambda_-)(\lambda-\lambda_+)(\lambda-3e_1)(\lambda-3e_2)(\lambda-3e_3),\\
\tXi_2(x,\lambda)&:=\Xi_2(x+\omega_3,\lambda)=9\wp(x+\omega_3)^2+3\lambda\wp(x+\omega_3)+\lambda^2-\frac{9}{4}g_2\\
&=9k^4\sn^4x+(3\lambda-6-6k^2)k^2\sn^2x+\lambda^2-(1+k^2)\lambda-2+5k^2-2k^4.
\end{align*}
Then, $Q_2(\lambda)>0$ is equivalent to
\[
\lambda\in\sigma_2:=(\lambda_-,3e_3)\cup(3e_2,3e_1)\cup(\lambda_+,\infty).
\]
We find eigenvalues on $\sigma_2$.
Proposition~\ref{S2L1} guarantees that $\tXi_2(x,\lambda)$ does not vanish for $\lambda\in\sigma_2$.
It follows from Proposition~\ref{S2P3} that the following $\phi^e$ and $\phi^o$ are two independent solutions of (\ref{SSE2}):
\[
\phi^e(x):=\sqrt{|\tXi_2(x,\lambda)|}\cos(\Theta(x,\lambda,k))\ \textrm{and}\ 
\phi^o(x):=\sqrt{|\tXi_2(x,\lambda)|}\sin(\Theta(x,\lambda,k)),
\]
where
\[
\Theta(x,\lambda,k):=\int_0^x\frac{\sqrt{Q_2(\lambda)}}{|\tXi_2(s,\lambda)|}ds.
\]
We define
\[
\calA_2(\lambda,k):=\left|\int_0^{K(k)}\frac{\sqrt{Q_2(\lambda)}}{\tXi_2(s,\lambda)}ds\right|.
\]
It follows from the same argument as in the case $\ell=1$ that $\phi^e$ and $\phi^o$ are solutions of (\ref{AE1}) if and only if
\[
2n\calA_2(\lambda,k)=2\pi j\ \textrm{for a nonnegative integer $j$.}
\]

We consider the case
\[
\lambda\in (\lambda_-,3e_3)\cup(3e_2,3e_1).
\]
Then, $\tXi_2(x,\lambda)$ can be factored as follows:
\[
\tXi_2(x,\lambda)=9(k^2\sn^2x+\alpha(\lambda))(k^2\sn^2x+\beta(\lambda)),
\]
where
\begin{align*}
\alpha(\lambda)&=\frac{1}{6}\left[\lambda-2(1+k^2)-\sqrt{3\left\{4(1-k^2+k^4)-\lambda^2\right\}}\right],\\
\beta(\lambda)&=\frac{1}{6}\left[\lambda-2(1+k^2)+\sqrt{3\left\{4(1-k^2+k^4)-\lambda^2\right\}}\right].
\end{align*}
Then, by direct calculation we obtain
\[
\frac{\sqrt{Q_2(\lambda)}}{\tXi_2(x,\lambda)}=
\frac{\sqrt{\alpha(\lambda)(\alpha(\lambda)+1)(\alpha(\lambda)+k^2)}}{\alpha(\lambda)+k^2\sn^2x}
-\frac{\sqrt{\beta(\lambda)(\beta(\lambda)+1)(\beta(\lambda)+k^2)}}{\beta(\lambda)+k^2\sn^2x}.
\]
Thus, we obtain
\[
\calA_2(\lambda,k)=\left|\calM(\alpha(\lambda),k)-\calM(\beta(\lambda),k)\right|.
\]
Next, we consider the case
\[
\lambda\in(\lambda_+,\infty).
\]
Then, $\tXi_2(x,\lambda)$ cannot be factored over $\R$.

\begin{lemma}\label{AL4}
For each fixed $k\in (0,1)$, the function $\calA_2(\lambda,k)$ is continuous for $\lambda\in\sigma_2$.
\end{lemma}
We omit the proof.

\begin{lemma}\label{AL5}
The following hold:\\
(i) $\lim_{\lambda\to (\lambda_-)^+}\calA_2(\lambda,k)=0$.\\
(ii) $\lim_{\lambda\to (3e_3)^-}\calA_2(\lambda,k)=\frac{\pi}{2}$.\\
(iii) $\lim_{\lambda\to (3e_2)^+}\calA_2(\lambda,k)=\frac{\pi}{2}$.\\
(iv) $\lim_{\lambda\to (3e_1)^-}\calA_2(\lambda,k)=\pi$.\\
(v) $\lim_{\lambda\to (\lambda_+)^+}\calA_2(\lambda,k)=\pi$.\\
(vi) $\lim_{\lambda\to\infty}\calA_2(\lambda,k)=\infty$.
\end{lemma}
\begin{proof}
We omit signs of convergence.\\
(i) As $\lambda\to\lambda_-$,
\[
\alpha(\lambda)\to\alpha(\lambda_-)=\frac{\lambda_--2-2k^2}{6}\ \textrm{and}\ 
\beta(\lambda)\to\beta(\lambda_-)=\frac{\lambda_--2-2k^2}{6},
\]
and hence $\alpha(\lambda_-)=\beta(\lambda_-)$. Therefore,
\[
\lim_{\lambda\to\lambda_-}\calA_2(\lambda,k)=
\left|\calM(\alpha(\lambda_-),k)-\calM(\beta(\lambda_-),k)\right|=0.
\]
(ii) As $\lambda\to 3e_3$,
\[
\alpha(\lambda)\to -1\ \textrm{and}\ \beta(\lambda)\to -k^2.
\]
By Lemma~\ref{SAL7}~(i) and (ii) we have
\[
\lim_{\lambda\to 3e_3}\calA_2(\lambda,k)
=\lim_{\lambda\to 3e_3}\left|\calM(\alpha(\lambda),k)-\calM(\beta(\lambda),k)\right|
=\left|0-\left(-\frac{\pi}{2}\right)\right|=\frac{\pi}{2}.
\]
(iii) As $\lambda\to 3e_2$,
\[
\alpha(\lambda)\to -1\ \textrm{and}\ \beta(\lambda)\to 0.
\]
By Lemma~\ref{SAL7}~(i) and (iii) we have
\[
\lim_{\lambda\to 3e_2}\calA_2(\lambda,k)
=\lim_{\lambda\to 3e_2}\left|\calM(\alpha(\lambda),k)-\calM(\beta(\lambda),k)\right|
=\left|0-\frac{\pi}{2}\right|=\frac{\pi}{2}.
\]
(iv) As $\lambda\to 3e_1$,
\[
\alpha(\lambda)\to -k^2\ \textrm{and}\ \beta(\lambda)\to 0.
\]
By Lemma~\ref{SAL7} (ii) and (iii) we have
\[
\lim_{\lambda\to 3e_1}\calA_2(\lambda,k)
=\lim_{\lambda\to 3e_1}\left|\calM(\alpha(\lambda),k)-\calM(\beta(\lambda),k)\right|
=\left|-\frac{\pi}{2}-\frac{\pi}{2}\right|=\pi.
\]
(v) Let
\[
a(\lambda):=\frac{1}{12k^4}\left\{\lambda^2-4(1-k^2+k^4)\right\}\ \textrm{and}\ 
b(\lambda):=\frac{-1}{6k^2}(\lambda-2-2k^2).
\]
Then, 
\[
\calA_2(\lambda,k)=\frac{2\sqrt{3(\lambda-3e_1)(\lambda-3e_2)(\lambda-3e_3)}}{9k^2}
\int_0^{K(k)}\frac{\sqrt{a(\lambda)}ds}{a(\lambda)+(b(\lambda)-\sn^2s)^2}.
\]
As $\lambda\to\lambda_+$,
\[
a(\lambda)\to 0\ \textrm{and}\ 
b(\lambda)\to b_0:=\frac{-1}{6k^2}(\lambda_++6e_3).
\]
By Lemma~\ref{SAL13} we have
\[
\lim_{\lambda\to\lambda_+}\calA_2(\lambda,k)
=\frac{2\sqrt{3(\lambda_+-3e_1)(\lambda_+-3e_2)(\lambda_+-3e_3)}}{9k^2}
\frac{\pi}{2\sqrt{b_0(1-b_0)(1-k^2b_0)}}.
\]
Using $\lambda_+=\sqrt{3g_2}$, $g_2=-4(e_1e_2+e_2e_3+e_3e_1)$ and $e_1+e_2+e_3=0$, we have
\begin{multline*}
\frac{2\sqrt{3}}{9k^2}\sqrt{(\lambda_+-3e_1)(\lambda_+-3e_2)(\lambda_+-3e_3)}
=\frac{2\sqrt{3}}{9k^2}\left\{
\lambda_+^3+9(e_1e_2+e_2e_3+e_3e_1)\lambda_+-27e_1e_2e_3\right\}^{1/2}\\
=\frac{\left(\sqrt{3}g_2\sqrt{g_2}-36e_1e_2e_3\right)^{1/2}}{3k^2}.
\end{multline*}
Using $e_3+k^2=e_2$ and $e_3+1=e_1$, we have
\begin{multline*}
\frac{\pi}{2\sqrt{b_0(1-b_0)(1-k^2b_0)}}=\frac{\pi}{2}\left\{
\frac{-1}{6k^2}(\lambda_++6e_3)\left(1+\frac{\lambda_++6e_3}{6k^2}\right)
\left(1+\frac{\lambda_++6e_3}{6}\right)\right\}^{-1/2}\\
=\frac{\pi}{2}\left\{
\frac{-1}{216k^4}(\lambda_++6e_1)(\lambda_++6e_2)(\lambda_++6e_3)\right\}^{-1/2}
=\frac{\pi}{2}\left\{
\frac{-1}{216k^4}\left(\lambda_+^3-9g_2\lambda_++216e_1e_2e_3\right)\right\}^{-1/2}\\
=\frac{3k^2\pi}{\left(\sqrt{3}g_2\sqrt{g_2}-36e_1e_2e_3\right)^{1/2}}.
\end{multline*}
Thus,
\[
\lim_{\lambda\to\lambda_+}\calA_2(\lambda,k)
=
\frac{\left(\sqrt{3}g_2\sqrt{g_2}-36e_1e_2e_3\right)^{1/2}}{3k^2}
\frac{3k^2\pi}{\left(\sqrt{3}g_2\sqrt{g_2}-36e_1e_2e_3\right)^{1/2}}
=\pi.
\]
(vi) Since $b(\lambda)=(2+2k^2-\lambda)/6k^2<0$ for large $\lambda>0$, we have
\begin{equation}\label{AL5E1}
\int_0^{K(k)}\frac{ds}{a(\lambda)+(b(\lambda)-\sn^2s)^2}\ge
\frac{K(k)}{a(\lambda)+(b(\lambda)-1)^2}
=\frac{9k^4K(k)}{(\lambda-3e_1)(\lambda-3e_3)},
\end{equation}
where we have used $a(\lambda)+(b(\lambda)-1)^2=(\lambda-3e_1)(\lambda-3e_3)/9k^4$.
Using (\ref{AL5E1}), we have
\begin{multline*}
\calA_2(\lambda,k)=\frac{\sqrt{(\lambda-\lambda_+)(\lambda-\lambda_-)
(\lambda-3e_1)(\lambda-3e_2)(\lambda-3e_3)}}{9k^4}
\int_0^{K(k)}\frac{ds}{a(\lambda)+(b(\lambda)-\sn^2s)^2}\\
\ge\sqrt{\frac{(\lambda-\lambda_-)(\lambda-3e_2)}{(\lambda-3e_1)(\lambda-3e_3)}}\sqrt{\lambda-\lambda_+}K(k)
\ge c\sqrt{\lambda-\lambda_+}K(k),
\end{multline*}
because there exists $c>0$ such that $\sqrt{\frac{(\lambda-\lambda_-)(\lambda-3e_2)}{(\lambda-3e_1)(\lambda-3e_3)}}>c$ for $\lambda>\lambda_+$.
Since
\[
\calA_2(\lambda,k)\ge c\sqrt{\lambda-\lambda_+}K(k)\to\infty
\ \textrm{as}\ \lambda\to\infty,
\]
the assertion (vi) holds.
\end{proof}

\begin{lemma}
For each fixed $k\in(0,1)$, the function $\calA_2(\lambda,k)$ is increasing for $\lambda\in\sigma_2$.
\end{lemma}
\begin{proof}
Let $\theta(\lambda):=\calA_2(\lambda,k)$.
In a similar way to the proof of Lemma~\ref{AL3} we can prove that $\theta(\lambda)$ is increasing in each connected component of $\sigma_2$.
By Lemma~\ref{AL5} we see the following:
\[
\lim_{\lambda\to\lambda_-}\theta(\lambda)<\theta(\lambda_1)<\lim_{\lambda\to 3e_3}\theta(\lambda)=\frac{\pi}{2}=
\lim_{\lambda\to 3e_2}\theta(\lambda)<\theta(\lambda_2)<\lim_{\lambda\to 3e_1}\theta(\lambda)=\pi=
\lim_{\lambda\to \lambda_+}\theta(\lambda)<\theta(\lambda_3)
\]
for ${\lambda_-}<\lambda_1<3e_3$, $3e_2<\lambda_2<3e_1$ and $\lambda_+<\lambda_3$.
Thus, $\theta (\lambda)$ is an increasing function on the whole set of $\sigma_2$.
\end{proof}

\begin{proof}[Proof of Theorem~\ref{BT}]
(i) We can obtain candidates in a similar way to the proof of Theorem~\ref{AT}~(i).
 We can check that five (resp.~three) pairs are eigenpairs for $n$ even (resp.~odd), using Example~\ref{S2EX1} ~(ii). We omit details.\\
(ii) Let us consider the first case.
Let $j\in\{1,2,\ldots,[\frac{n-1}{2}]\}$ be fixed.
Let $\tlambda=\lambda^{(n)}_{2j-1}=\lambda^{(n)}_{2j}$.
We consider the equation
\begin{equation}\label{BTE1}
\calA_2(\lambda,k)=\frac{j\pi}{n}.
\end{equation}
Lemmas~\ref{AL4} and \ref{AL5} indicate that a solution $\tlambda$ of (\ref{BTE1}) is unique and $\lambda_-<\tlambda<3e_3$.
Since
\begin{equation}\label{BTE1+}
-2\sqrt{1-k^2+k^4}<\tlambda<-1-k^2,
\end{equation}
we have
\[
3<\frac{-\tlambda+2-4k^2}{1-k^2}<\frac{2}{1-k^2}\left(\sqrt{1-k^2+k^4}+1-2k^2\right)
=\frac{6k^2}{\sqrt{1-k^2+k^4}-1+2k^2}\to 3\ \textrm{as}\ k\to 1.
\]
Thus,
\[
\frac{-\tlambda+2-4k^2}{1-k^2}\to 3\ \textrm{as}\ k\to 1.
\]
By (\ref{BTE1+}) we have
\begin{equation}\label{BTE2+}
0<\frac{\sqrt{4(1-k^2+k^4)-\tlambda^2}}{\sqrt{3}(1-k^2)}<1.
\end{equation}
Letting $k\to 1$, we have a convergent subsequence of $\tlambda$ which is still denoted by $\tlambda$.
Then there exists $\lambda^*\in[0,1]$ such that
\[
\frac{\sqrt{4(1-k^2+k^4)-\tlambda^2}}{\sqrt{3}(1-k^2)}\to \sqrt{\lambda^*}
\ \textrm{as}\ k\to 1.
\]
Then, by (\ref{BTE1+}) and (\ref{BTE2+}) we have
\begin{align}
\frac{-\alpha(\tlambda)-k^2}{1-k^2}&=\frac{1}{6}\frac{-\tlambda+2-4k^2}{1-k^2}
+\frac{1}{2}\frac{\sqrt{4(1-k^2+k^4)-\tlambda^2}}{\sqrt{3}(1-k^2)}\to\frac{1+\sqrt{\lambda^*}}{2}
\ \textrm{as}\ k\to 1,\label{BTE++}\\
\frac{-\beta(\tlambda)-k^2}{1-k^2}&=\frac{1}{6}\frac{-\tlambda+2-4k^2}{1-k^2}
-\frac{1}{2}\frac{\sqrt{4(1-k^2+k^4)-\tlambda^2}}{\sqrt{3}(1-k^2)}\to\frac{1-\sqrt{\lambda^*}}{2}
\ \textrm{as}\ k\to 1.\nonumber
\end{align}
By Lemma~\ref{SAL11} we see that, as $k\to 1$,
\begin{multline*}
\left(\frac{j\pi}{n}=\right)\calA_2(\tlambda,k)\to
\left|
-\frac{\pi}{2}+\tan^{-1}\sqrt{\frac{1-\sqrt{\lambda^*}}{1+\sqrt{\lambda^*}}}
-\left(-\frac{\pi}{2}+\tan^{-1}\sqrt{\frac{1+\sqrt{\lambda^*}}{1-\sqrt{\lambda^*}}}\right)
\right|\\
=\left|-\tan^{-1}\sqrt{\frac{1+\sqrt{\lambda^*}}{1-\sqrt{\lambda^*}}}-
\left(-\frac{\pi}{2}+\tan^{-1}\sqrt{\frac{1+\sqrt{\lambda^*}}{1-\sqrt{\lambda^*}}}\right)\right|
=2\tan^{-1}\sqrt{\frac{1+\sqrt{\lambda^*}}{1-\sqrt{\lambda^*}}}-\frac{\pi}{2}.
\end{multline*}
Solving 
\[
\frac{j\pi}{n}=2\tan^{-1}\sqrt{\frac{1+\sqrt{\lambda^*}}{1-\sqrt{\lambda^*}}}-\frac{\pi}{2}
\]
with respect to $\lambda^*$, we have
\[
\lambda^*=\sin^2\left(\frac{j\pi}{n}\right).
\]
Using (\ref{BTE++}), we have
\begin{equation}\label{BTE4}
\alpha(\tlambda)+k^2=-\frac{1}{2}\left(\sin\left(\frac{j\pi}{n}\right)+1\right)(1-k^2)+o(1-k^2).
\end{equation}
Since $\lambda_-<\tlambda<3e_1$, $\tlambda$ is the smaller root of
\[
\lambda^2-(3\alpha+1+k^2)\lambda+9\alpha^2+6(1+k^2)\alpha-2+5k^2-2k^4=0.
\]
Note that the larger root is in $(3e_2,3e_1)$.
By (\ref{BTE4}) we have
\begin{align*}
\tlambda &=\frac{1}{2}\left\{
3\alpha+1+k^2-3\sqrt{(1-k^2)^2-2(1+k^2)\alpha-3\alpha^2}\right\}\\
&=\frac{1}{2}\left[
3\alpha+1+k^2-3\left\{1+2(\alpha+k^2)-3(\alpha+k^2)^2-4(\alpha+k^2)(1-k^2)\right\}^{1/2}\right]\\
&=\frac{1}{2}\left[
3\alpha+1+k^2-3\left\{
1+\frac{1}{2}\left\{
2(\alpha+k^2)-3(\alpha+k^2)^2-4(\alpha+k^2)(1-k^2)\right\}\right.\right.\\
&\qquad \left.\left.-\frac{4}{8}(\alpha+k^2)^2+o((1-k^2)^2)
\right\}
\right]\\
&=-2+(1-k^2)+\frac{3}{4}\left(\sin^2\left(\frac{j\pi}{n}\right)-1\right)(1-k^2)^2+o((1-k^2)^2)
\ \textrm{as}\ k\to 1.
\end{align*}

Next, we consider the second case.
Let $j\in\{[\frac{n+2}{2}],\ldots,n-1\}$ be fixed. 
Let $\tlambda=\lambda^{(n)}_{2j-1}=\lambda^{(n)}_{2j}$ for simplicity.
We consider (\ref{BTE1}).
Lemmas~\ref{AL4} and \ref{AL5} indicate that a solution $\tlambda$ of (\ref{BTE1}) is unique and $3e_2<\tlambda<3e_1$.
By elementary argument we see that $-1<\alpha(\tlambda)<-k^2$. Therefore,
\[
0<\frac{-\alpha(\tlambda)-k^2}{1-k^2}<1.
\]
Letting $k\to 1$, we have a convergent subsequence of $\tlambda$ which is denoted by $\tlambda$. Then,
\begin{equation}\label{BTE5}
\textrm{there exists $\alpha^*\in[0,1]$ such that $\lim_{k\to 1}\frac{-\alpha(\tlambda)-k^2}{1-k^2}=\alpha^*$.}
\end{equation}
By Lemma~\ref{SAL11} we have
\begin{equation}\label{BTE6}
\calM(\alpha(\tlambda),k)\to -\left(\frac{\pi}{2}-\tan^{-1}\sqrt{\frac{\alpha^*}{1-\alpha^*}}\right)
\ \textrm{as}\ k\to 1.
\end{equation}
On the other hand, by elementary argument we see that $\beta(3e_2)=\beta(3e_1)$, $\beta(\lambda)>0$ for $3e_2<\lambda<3e_1$ and $\beta(\lambda)$ has a unique maximum point $\hlambda$ in $3e_2<\lambda<3e_1$ which satisfies $\sqrt{3\left\{4(1-k^2+k^4)-\hlambda^2\right\}}=3\hlambda$. Hence,
\[
0\le\beta(\tlambda)\le\beta(\hlambda)=\frac{1}{6}\left\{\hlambda-2(1+k^2)+3\hlambda\right\}
\le\frac{1}{6}\left\{12e_1-2(1+k^2)\right\}=1-k^2.
\]
In particular, $\beta(\tlambda)\to 0$ as $k\to 1$.
Using Lemma~\ref{SAL2}, we have
\begin{equation}\label{BTE7}
0\le\sqrt{\beta(\tlambda)}K(k)\le\sqrt{1-k^2}K(k)
=\sqrt{1-k^2}\left(\log\frac{1}{\sqrt{1-k^2}}+2\log 2+o(1)\right)\to 0
\ \textrm{as}\ k\to 1.
\end{equation}
Let $J(\nu,k)$ be defined by (\ref{SAL10E1}).
By Lemma~\ref{SAL10} and (\ref{BTE7}) we have
\begin{equation}\label{BTE8}
\calM(\beta(\tlambda),k)=\sqrt{\beta(\tlambda)+1}J\left(\frac{k^2}{\beta(\tlambda)},k\right)
+\sqrt{\frac{\beta(\tlambda)(\beta(\tlambda)+1)}{\beta(\tlambda)+k^2}}K(k)
\to\frac{\pi}{2}\ \textrm{as}\ k\to 1.
\end{equation}
Thus, by (\ref{BTE6}) and (\ref{BTE8}) we see that, as $k\to 1$,
\begin{multline*}
\left(\frac{j\pi}{n}=\right)
\calA_2(\tlambda,k)=\left|\calM(\beta(\tlambda),k)-\calM(\alpha(\tlambda),k)\right|\\
\to\left|\frac{\pi}{2}+\left(\frac{\pi}{2}-\tan^{-1}\sqrt{\frac{\alpha^*}{1-\alpha^*}}\right)\right|
=\pi-\tan^{-1}\sqrt{\frac{\alpha^*}{1-\alpha^*}}.
\end{multline*}
Solving
\[
\frac{j\pi}{n}=\pi-\tan^{-1}\sqrt{\frac{\alpha^*}{1-\alpha^*}}
\]
with respect to $\alpha^*$, we have
\[
\alpha^*=\sin^2\left(\frac{j\pi}{n}\right).
\]
By (\ref{BTE5}) we have
\begin{equation}\label{BTE9}
\alpha(\tlambda)+k^2=-\left(\sin^2\left(\frac{j\pi}{n}\right)+o(1)\right)(1-k^2)
\ \textrm{as}\ k\to 1.
\end{equation}
Since $3e_2<\tlambda<3e_1$, $\tlambda$ is the larger root of
\[
\lambda^2-(3\alpha+1+k^2)\lambda+9\alpha^2+6(1+k^2)\alpha-2+5k^2-2k^4=0.
\]
Note that the smaller root is in $(\lambda_-,3e_3)$.
Using (\ref{BTE9}), we have
\begin{align*}
\tlambda &=\frac{1}{2}\left\{3\alpha+1+k^2+3\sqrt{(1-k^2)^2-2(1+k^2)\alpha-3\alpha^2}\right\}\\
&=\frac{1}{2}\left[3\alpha+1+k^2+3\left\{1+2(\alpha+k^2)+o(1-k^2)\right\}^{1/2}\right]\\
&=\frac{1}{2}\left[3\alpha+1+k^2+3\left\{1+(\alpha+k^2)+o(1-k^2)\right\}\right]\\
&=1+\left(1-3\sin^2\left(\frac{j\pi}{n}\right)+o(1)\right)(1-k^2)\ \textrm{as}\ k\to 1.
\end{align*}

We consider the third case.
Let $j\in\{n+1,n+2,\ldots\}$.
Let $\tlambda=\lambda^{(n)}_{2j-1}=\lambda^{(n)}_{2j}$ for simplicity.
We have
\[
\frac{j\pi}{n}=\calA_2(\tlambda,k)\ge c \sqrt{\tlambda-\lambda_+}K(k).
\]
This implies that $\lim_{k\to 1}\left(\tlambda-\lambda_+\right)=0$, and hence
\begin{equation}\label{BTE10}
\lim_{k\to 1}\tlambda=2.
\end{equation}
Let
\[
a(\lambda):=\frac{1}{12k^4}\left\{\lambda^2-4\left(1-k^2+k^4\right)\right\}
\ \textrm{and}\ 
b(\lambda):=\frac{1}{6k^2}\left(2+2k^2-\lambda\right).
\]
Then,
\[
\lim_{k\to 1}a(\tlambda)=0\ \textrm{and}\ b_0:=\lim_{k\to 1}b(\tlambda)=\frac{1}{3}.
\]
Moreover,
\[
\calA_2(\lambda,k)=\frac{2\sqrt{3a(\lambda-3e_1)(\lambda-3e_2)(\lambda-3e_3)}}{9k^2}
\int_0^{K(k)}\frac{ds}{a+(b-\sn^2s)^2}.
\]
Using (\ref{BTE10}),
\[
\sqrt{a(\lambda)}=\frac{1}{2\sqrt{3}k^2}\sqrt{(\lambda-\lambda_+)(\lambda-\lambda_-)}
\ \textrm{and}\ 
a(\lambda)+(b(\lambda)-1)^2=\frac{1}{9k^4}(\lambda-3e_1)(\lambda-3e_3),
\]
by Lemma~\ref{SAL12} we have
\begin{align*}
\sqrt{\tlambda-\lambda_+}K(k)
&=\int_0^{K(k)}\frac{\sqrt{\tlambda-\lambda_+}\left\{a+(b-1)^2\right\}}{a+(b-\sn^2s)^2}ds
-\frac{\sqrt{\tlambda-\lambda_+}\left\{a+(b-1)^2\right\}}{\sqrt{a}}\tilde{J}(a,b,k)\\
&=\sqrt{\frac{(\tlambda-3e_1)(\tlambda-3e_3)}{(\tlambda-\lambda_-)(\tlambda-3e_2)}}\calA_2(\tlambda,k)
-\frac{2\sqrt{3}(\tlambda-3e_1)(\tlambda-3e_3)}{9k^2\sqrt{\tlambda-\lambda_-}}\tilde{J}(a,b,k)\\
&\to\frac{j\pi}{n}-\pi\ \textrm{as}\ k\to 1.
\end{align*}
Here we used
\begin{align*}
&\lim_{k\to 1}\sqrt{\frac{(\tlambda-3e_1)(\tlambda-3e_3)}{(\tlambda-\lambda_-)(\tlambda-3e_2)}}
=\sqrt{\frac{(2-1)\{2-(-2)\}}{\{2-(-2)\}(2-1)}}=1,\\
&\lim_{k\to 1}\frac{2\sqrt{3}(\tlambda-3e_1)(\tlambda-3e_3)}{9k^2\sqrt{\tlambda-\lambda_-}}\tilde{J}(a,b,k)
=\frac{2\sqrt{3}(2-1)\{2-(-2)\}}{9\sqrt{2-(-2)}}\frac{\pi}{2\sqrt{\frac{1}{3}}\left(1-\frac{1}{3}\right)}=\pi.
\end{align*}
Lemma~\ref{SAL2} indicates that $(1-k^2)K(k)^2\to 0$ as $k\to 1$, and hence
\begin{equation}\label{BTE11}
1-k^2=o\left(\frac{1}{K(k)^2}\right).
\end{equation}
Using (\ref{BTE11}), we have
\begin{align*}
\tlambda &=\lambda_++\frac{(j-n)^2\pi^2}{n^2}\frac{1}{K(k)^2}+o\left(\frac{1}{K(k)^2}\right)\\
&=2\left\{ 1-(1-k^2)k^2\right\}^{\frac{1}{2}}+\frac{(j-n)^2\pi^2}{n^2}\frac{1}{K(k)^2}+o\left(\frac{1}{K(k)^2}\right)\\
&=2+\frac{(j-n)^2\pi^2}{n^2}\frac{1}{K(k)^2}+o\left(\frac{1}{K(k)^2}\right).
\end{align*}
The set $\{\lambda^{(n)}_j\}_{j=0}^{\infty}$ consist of all the eigenvalues, since we have examined all $\lambda\in{\rm closure}(\sigma_2)$ in proofs of Theorem~\ref{BT}~(i) and (ii).
Every eigenvalue in Theorem~\ref{BT}~(ii) has multiplicity $2$, since $\phi^e$ and $\phi^o$ are solutions of (\ref{AE1}).
The proof is complete.
\end{proof}

\section{Applications}
In this section let $u(y)$ denote an unknown function of nonlinear problems, and let $\mu^{(m)}_j$ denote an eigenvalue for a linearization around an $m$-mode solution $u_m(y)$.
Moreover, in the case of a periodic or Neumann boundary condition $j$ starts from $0$, {\it i.e.,} the first eigenvalue is $\mu^{(m)}_0$.
However in the case of a Dirichlet  boundary condition $j$ starts from $1$, {\it i.e.,} the first eigenvalue is $\mu^{(m)}_1$.
\subsection{Allen-Cahn equation}
(1) We consider the nonlinear problem with periodic boundary condition:
\[
\e^2u''+u-u^3=0\ \textrm{for}\ y\in \R/\Z.
\]
All nontrivial solutions can be expressed as
\[
\e_m=\frac{1}{4m\sqrt{1+k^2}K(k)}\ \textrm{and}\ u^{\pm}_m(y)=\pm\sqrt{\frac{2k^2}{1+k^2}}\sn(4mK(k)y+y_0,k)
\]
for $y_0\in\R$, $m=1,2,\ldots$ and $0<k<1$.
We consider the solutions with $y_0=0$.
The linearized eigenvalue problem becomes
\[
\e^2\psi''+\left\{1-3(u^{\pm}_m)^2\right\}\psi=-\mu\psi\ \textrm{for}\ y\in\R/\Z.
\]
Since $1-3(u^+_m)^2=1-3(u^-_m)^2$, an eigenvalue for $u^+_m$ is equal to that for $u^-_m$, and hence $\mu^{(m)}_j$ denotes the eigenvalue for both $u^+_m$ and $u^-_m$.
Then, the linearization problem around $u^{\pm}_m$ is
\[
-\frac{1}{16m^2(1+k^2)K(k)^2}\psi''+\left\{-1+\frac{6k^2}{1+k^2}\sn^2(4mK(k)y,k)\right\}\psi=\mu\psi
\ \textrm{for}\ y\in \R/ \Z.
\]
Let $x:=4mK(k)y$ and $\phi(x):=\psi(y)$. Then,
\begin{equation}\label{S6E1}
-\phi''+\left\{-2-2k^2+6k^2\sn^2(x,k)\right\}\phi=(1+k^2)(\mu-1)\phi\ \textrm{for}\ x\in\R/4mK(k)\Z.
\end{equation}
The problem (\ref{S6E1}) is equivalent to (\ref{l=2}) with $n=2m$.
Thus, $(1+k^2)(\mu^{(m)}_j-1)=\lambda^{(2m)}_j$ for $j=0,1,2,\ldots$, and hence
\[
\mu_j^{(m)}=\frac{1}{1+k^2}\lambda^{(2m)}_j+1\ \textrm{for}\ j=0,1,2,\ldots.
\]
(2) We consider the Dirichlet problem
\[
\begin{cases}
\e^2u''+u-u^3=0 & \textrm{for}\ 0<y<1,\\
u(0)=u(1)=0.
\end{cases}
\]
Then, all nontrivial solutions can be expressed as
\[
\e_m=\frac{1}{2m\sqrt{1+k^2}K(k)}\ \textrm{and}\ u^{\pm}_m(y)=\pm\sqrt{\frac{2k^2}{1+k^2}}\sn(2mK(k)y,k)
\]
for $m=1,2,\ldots$ and $0<k<1$.
The linearization problem around $u^{\pm}_m$ is
\[
\begin{cases}
-\frac{1}{4m^2(1+k^2)K(k)^2}\psi''+\left\{-1+\frac{6k^2}{1+k^2}\sn^2(2mK(k)y,k)\right\}\psi=\mu\psi
\ \textrm{for}\ 0<y<1,\\
\psi(0)=\psi(1)=0.
\end{cases}
\]
Let $x:=2mK(k)y$ and $\phi(x)=\psi(y)$. Then,
\[
\begin{cases}
-\phi''+\left\{-2-2k^2+6k^2\sn^2(x,k)\right\}\phi=(1+k^2)(\mu-1)\phi\ \textrm{for}\ 0<x<2mK(k),\\
\phi(0)=\phi(2mK(k))=0.
\end{cases}
\]
By odd reflection we extend $\phi(x)$ to $\tphi(x)$ defined on $\R$.
Then, $\tphi(x)$ satisfies
\begin{equation}\label{S6E2}
\begin{cases}
-\tphi''+\left\{-2-2k^2+6k^2\sn^2(x,k)\right\}\tphi=(1+k^2)(\mu-1)\tphi &\textrm{for}\ x\in\R,\\
\tphi(x+4mK(k))=\tphi(x) & \textrm{for}\ x\in\R,\\
\tphi(0)=\tphi(2mK(k))=0.
\end{cases}
\end{equation}
We choose all eigenfunctions of (\ref{l=2}) with $n=2m$ that satisfy (\ref{S6E2}).
Since $n(=2m)$ is even, in Theorem~\ref{BT}~(i) only $\phi_{n}(x)$ and $\phi_{2n-1}(x)$ satisfy (\ref{S6E2}).
In Theorem~\ref{BT}~(ii) every eigenvalue has multiplicity $2$, {\it i.e.,} $\lambda^{(2m)}_{j-1}=\lambda^{(2m)}_j$ for $j\in 2\N\setminus\{2m,4m\}$.
An eigenfunction $\phi^o(x)$ associated with $\lambda^{(2m)}_j$, $j\in 2\N\setminus\{2m,4m\}$, satisfies (\ref{S6E2}).
Thus, we obtain
\[
\mu^{(m)}_j=\left\{
\begin{tabular}{llr}
$1+\lambda^{(2m)}_{2j}/(1+k^2)$ & $\textrm{for}\ j\in\{1,2,\ldots,m-1\}$, & \textrm{(by (ii))}\\[5pt]
$1+\lambda^{(2m)}_{2m}/(1+k^2)=3k^2/(1+k^2)$ & \textrm{for}\ $j=m$, & \textrm{(by (i))}\\[5pt]
$1+\lambda^{(2m)}_{2j}/(1+k^2)$ & $\textrm{for}\ j\in\{m+1,\ldots,2m-1\}$, & $\textrm{(by (ii))}$\\[5pt]
$1+\lambda^{(2m)}_{4m-1}/(1+k^2)=3/(1+k^2)$ & $\textrm{for}\ j=2m$, & \textrm{(by (i))}\\[5pt]
$1+\lambda^{(2m)}_{2j}/(1+k^2)$ & $\textrm{for}\ j\in\{2m+1,2m+2,\ldots\}$.  &$\textrm{(by (ii))}$
\end{tabular}
\right.
\]
It is equivalent to the following:
\[
\mu^{(m)}_j=1+\frac{\lambda^{(2m)}_{2j}}{1+k^2}\ \textrm{for}\ j\in\N\setminus\{2m\},\qquad \mu^{(m)}_{2m}=1+\frac{\lambda^{(2m)}_{4m-1}}{1+k^2}.
\]
(3) We consider the Neumann problem
\begin{equation}\label{S2E21}
\begin{cases}
\e^2u''+u-u^3=0 & \textrm{for}\ 0<y<1,\\
u'(0)=u'(1)=0.
\end{cases}
\end{equation}
All nontrivial solutions can be expressed by
\[
\e_m:=\frac{1}{2m\sqrt{1+k^2}K(k)}\ \textrm{and}\ 
u^{\pm}_m(y):=\pm\sqrt{\frac{2k^2}{1+k^2}}\sn\left((2my+1)K(k),k\right)
\]
for $m=1,2,\ldots$ and $0<k<1$.
The linearization problem around $u^{\pm}_m$ is
\[
\begin{cases}
-\frac{1}{4m^2(1+k^2)K(k)^2}\psi''+\left\{-1+\frac{6k^2}{1+k^2}\sn^2\left((2my+1)K(k),k\right)
\right\}\psi=\mu\psi & \textrm{for}\ 0<y<1,\\
\psi'(0)=\psi'(1)=0.
\end{cases}
\]
Let $x:=(2my+1)K(k)$ and $\phi(x):=\psi(y)$. Then,
\[
\begin{cases}
-\phi''+\left\{-2-2k^2+6k^2\sn^2(x,k)\right\}\phi=(1+k^2)(\mu-1)\phi & \textrm{for}\ K(k)<x<(2m+1)K(k),\\
\phi'(K(k))=\phi'((2m+1)K(k))=0.
\end{cases}
\]
By even reflection we extend $\phi(x)$ to $\tphi(x)$ defined on $\R$.
Then, $\tphi(x)$ satisfies
\begin{equation}\label{S6E3}
\begin{cases}
-\tphi''+\left\{-2-2k^2+6k^2\sn^2(x,k)\right\}\tphi=(1+k^2)(\mu-1)\tphi & \textrm{for}\ x\in\R,\\
\tphi(x+4mK(k))=\tphi(x) & \textrm{for}\ x\in\R,\\
\tphi'(K(k))=\tphi'((2m+1)K(k))=0.
\end{cases}
\end{equation}
We choose all eigenfunctions of (\ref{l=2}) with $n=2m$ that satisfy (\ref{S6E3}).
Since $n(=2m)$ is even, in Theorem~\ref{BT}~(i) only $\phi_0(x)$, $\phi_n(x)$ and $\phi_{2n}(x)$ satisfy (\ref{S6E3}).
In Theorem~\ref{BT}~(ii) every eigenvalue has multiplicity $2$.
An eigenfunction
\[
(\cos x_0)\phi^e(x)+(\sin x_0)\phi^o(x)
=\sqrt{|\tXi_2(x,\lambda)|}\cos\left(
\int_0^x\frac{\sqrt{Q_2(\lambda)}}{|\tXi_2(s,\lambda)|}ds
-\int_0^{K(k)}\frac{\sqrt{Q_2(\lambda)}}{|\tXi_2(s,\lambda)|}ds\right)
\]
associated with $\lambda^{(2m)}_j$, $j\in 2\N\setminus\{2m,4m\}$, satisfies (\ref{S6E3}), where $x_0:=\int_0^{K(k)}\frac{\sqrt{Q_2(\lambda)}}{|\tXi_2(s,\lambda)|}ds$.
Since $\{0,2m,4m\}\cup(2\N\setminus\{2m,4m\})=\{0,2,4,6,\ldots\}$, we obtain
\[
\mu^{(m)}_j=\frac{\lambda^{(2m)}_{2j}}{1+k^2}+1\ \textrm{for}\ j\in\{0,1,2,\ldots\}.
\]

\subsection{Scalar field equation}
(4) In this subsection we consider only periodic boundary value problem
\begin{equation}\label{S62E1}
\e^2u''-u+u^3=0\ \textrm{for}\ y\in\R/\Z.
\end{equation}
Dirichlet and Neumann problems can be treated in the same way as in Subsection~6.1.
All sign-changing solutions of (\ref{S62E1}) can be expressed by
\[
\e_m:=\frac{1}{4m\sqrt{2k^2-1}K(k)}\ \textrm{and}\ 
u^{(c,\pm)}_m(y):=\pm\sqrt{\frac{2k^2}{2k^2-1}}\cn(4mK(k)y+y_0,k)
\]
for $y_0\in\R$, $m=1,2,\ldots$ and $1/\sqrt{2}<k<1$.
We consider the case $y_0=0$.
Using the same method as the problem (\ref{S2E21}), we obtain
\[
-\phi''+\left\{-2-2k^2+6k^2\sn^2(x,k)\right\}\phi=(2k^2-1)(\mu+1)\phi
\ \textrm{for}\ x\in\R/4mK(k)\Z.
\]
Comparing this problem with (\ref{l=2}), we obtain the following relation:
\[
\mu^{(m)}_j=
\frac{\lambda^{(2m)}_j}{2k^2-1}-1\ \textrm{for}\ j=0,1,2,\ldots.
\]
(5) The problem (\ref{S62E1}) has the following positive and negative solutions:
\[
\e_m:=\frac{1}{2m\sqrt{2-k^2}K(k)}\ \textrm{and}\ 
u^{(d,\pm)}_m(y):=\pm\sqrt{\frac{2}{2-k^2}}\dn(2mK(k)y+y_0,k)
\]
for $y_0\in\R$, $m=1,2,\ldots$ and $0<k<1$.
See \cite{MTW25} for details.
We also consider the case $y_0=0$. Then, we have
\[
-\phi''+\left\{-2-2k^2+6k^2\sn^2(x,k)\right\}\phi=(2-k^2)(\mu+1)\phi
\ \textrm{for}\ x\in\R/2mK(k)\Z.
\]
In this case the following relation holds:
\[
\mu^{(m)}_j=
\frac{\lambda^{(m)}_j}{2-k^2}-1\ \textrm{for}\ j=0,1,2,\ldots.
\]
\subsection{sine-Poisson equation and other equations}
(6) We consider the sine-Poisson equation
\[
\e^2u''+\sin u=0\ \textrm{for}\ y\in\R/\Z.
\]
This problem has nontrivial solutions
\[
\e_m:=\frac{1}{4mK(k)}\ \textrm{and}\ 
u^{\pm}_m(y):=\pm 2\sin^{-1}\left(k\sn(4mK(k)y+y_0,k)\right).
\]
for $y_0\in\R$, $m=1,2,\ldots$ and $0<k<1$.
See \cite{WY08} for details.
We consider the case $y_0=0$.
Let $x:=4mK(k)y$. Then the linearized eigenvalue problem can be transformed into
\[
-\phi''+\left\{-1-k^2+2k^2\sn^2(x,k)\right\}\phi=(\mu-k^2)\phi\ \textrm{for}\ 
x\in\R/4mK(k)\Z.
\]
Thus, an eigenvalue $\mu^{(m)}_j$ can be related to the eigenvalue $\alpha^{(2m)}_j$ of (\ref{l=1}) with $n=2m$.
Specifically, we have
\[
\mu^{(m)}_j=\alpha^{(2m)}_j+k^2\ \textrm{for}\ j=0,1,2,\ldots.
\]
(7) Details of this case are omitted.
The eigenvalue relation is given by (\ref{S1E14+}).\\
(8) We consider the sinh-Poisson equation
\[
\e^2u''+\sinh u=0\ \textrm{for}\ y\in\R/\Z.
\]
All nontrivial solutions can be expressed by
\begin{multline*}
\e_m:=\frac{1}{4m\sqrt{1-k^2}K(k)}\ \textrm{and}\\
u^{\pm}_m(y):=\pm\left[ 2\log\left\{\dn(4mK(k)y+y_0,k)+k\cn(4mK(k)y+y_0,k)\right\}-\log(1-k^2)\right].
\end{multline*}
Details can be found in \cite{AMW23}.
We consider the case $y_0=0$.
Let $x:=4mK(k)y$.
Then the linearized eigenvalue problem can be transformed into
\[
-\phi''+\left\{-1-k^2+2k^2\sn^2(x,k)\right\}\phi=(1-k^2)\mu\phi\ \textrm{for}\ 
x\in\R/4mK(k)\Z.
\]
Therefore,
\[
\mu^{(m)}_j=\frac{\alpha^{(2m)}_j}{1-k^2}\ \textrm{for}\ j=0,1,2,\ldots.
\]
(9) We consider the Dirichlet problem
\[
\begin{cases}
\e^2u''+{\sinh} u=0 & \textrm{for}\ -1<y<1,\\
u(-1)=u(1)=0.
\end{cases}
\]
All positive solutions can be expressed as
\[
\e:=\frac{1}{\sqrt{1-k^2}K(k)}\ \textrm{and}\ 
u(y):=2\sinh^{-1}\left(\sqrt{\frac{k^2}{1-k^2}}\cn(K(k)y,k)\right)
\]
for $0<k<1$.
Let $x:=K(k)y$.
The linearization problem becomes
\[
\begin{cases}
-\phi''+\left\{-1-k^2+2k^2\sn^2(x,k)\right\}\phi=(1-k^2){\mu}\phi & \textrm{for}\ -K(k)<x<K(k),\\
\phi(-K(k))=\phi(K(k))=0.
\end{cases}
\]
By odd reflection we extend $\phi(x)$ to $\tphi(x)$ defined on $\R$.
Then $\tphi$ satisfies
\begin{equation}\label{S63E2}
\begin{cases}
-\tphi''+\left\{-1-k^2+2k^2\sn^2(x,k)\right\}\tphi=(1-k^2)\mu\tphi & \textrm{for}\ x\in\R,\\
\tphi(x+4K(k))=\tphi(x) & \textrm{for}\ x\in\R,\\
\tphi(-K(k))=\tphi(K(k))=0.
\end{cases}
\end{equation}
Since $\tphi$ is $4K(k)$-periodic, we set $n=2$.
In Theorem~\ref{AT}~(i) only $\phi_{n-1}(x)$ satisfies (\ref{S63E2}).
Every eigenfunction in Theorem~\ref{AT}~(ii) has multiplicity $2$, {\it i.e.,} $\alpha^{(2)}_{j-1}=\alpha^{(2)}_j$ for $j\in 2\N\setminus\{2\}$.
An eigenfunction $-(\sin x_0)\phi^e(x)+(\cos x_0)\phi^o(x)$ associated with $\alpha^{(2)}_j$, $j\in \{3,5,7,\ldots\}$, satisfies (\ref{S63E2}), where $x_0=\int_0^{K(k)}\frac{\sqrt{Q_1(\lambda)}}{\tXi_1(y,\lambda)}dy$.
Since $\{1\}\cup\{3,5,7,\ldots\}=\{1,3,5,\ldots\}$, we obtain
\[
\mu_j={\frac{\alpha^{(2)}_{2j-1}}{1-k^2}}\ \textrm{for}\ j=1,2,3,\ldots.
\]
\subsection{1D Gel'fand problem}
We consider the Dirichlet problem
\[
\begin{cases}
\e^2u''+e^u=0 & \textrm{for}\ -1<y<1,\\
u(-1)=u(1)=0.
\end{cases}
\]
Then, all solutions can be written as follows:
\[
\e:=\frac{\cosh\tau}{\sqrt{2}\tau}\ \textrm{and}\ 
u(y):=2\log\frac{\cosh\tau}{\cosh\tau y}
\]
for $\tau>0$.
Let $x:=\tau y$. The linearization problem can be transformed into the following:
\begin{equation}\label{S64E1}
\begin{cases}
-\eta''-2(\sech^2x)\eta=2\mu(\sech^2\tau)\eta & \textrm{for}\ -\tau<x<\tau,\\
\eta(-\tau)=\eta(\tau)=0,
\end{cases}
\end{equation}
where $\eta(x)$ is an unknown function.
We consider the following ODE
\begin{equation}\label{S64E2}
-\phi''-2(\sech^2x)\phi=\alpha\phi\ \textrm{for}\ x\in\R,
\end{equation}
where $\phi(x)$ is an unknown function.
The equation (\ref{S64E2}) has the P\"{o}schl-Teller potential $-\ell(\ell+1)\sech^2x$ with $\ell=1$ for which all eigenvalues of $-\phi''-\ell(\ell+1)(\sech^2x)\phi=\alpha\phi$ on $L^2(\R)$ can be obtained explicitly, {\it i.e.}, the eigenvalues are $\{-1,-4,-9,\ldots,-\ell^2\}$.
It is known that the spectral set of (\ref{S64E2}) is $\{-1\}\cup[0,\infty)$, where $[0,\infty)$ is a continuous spectrum.
Bounded solutions of the ODE in (\ref{S64E2}) are given by
\[
\begin{aligned}
&\left\{ 
\begin{aligned}
\phi^{+,e}(x)&=\sqrt{\alpha+\tanh^2x}\cos\left(\sqrt{\alpha}x+\tan^{-1}\left(\frac{\tanh x}{\sqrt{\alpha}}\right)\right)\\
\phi^{+,o}(x)&=\sqrt{\alpha+\tanh^2x}\sin\left(\sqrt{\alpha}x+\tan^{-1}\left(\frac{\tanh x}{\sqrt{\alpha}}\right)\right)
\end{aligned}
\right.
\textrm{for}\ \alpha>0,\\
&\quad \phi^{0,o}(x)=\tanh x\ \textrm{for}\ \alpha=0,\\
&\quad \phi^{-1,e}(x)=\sech x\ \textrm{for}\ \alpha=-1.
\end{aligned}
\]
Therefore, putting $\alpha=2\mu\sech^2\tau$ and finding all solutions satisfying $\phi(\pm \tau)=0$, we obtain all eigenvalues $\mu_j$.
Details can be found in \cite{MW19}.

Now, let us study a relation between (\ref{S64E2}) and (\ref{AE0}) on $X^{(2)}_k$.
It is known that
\[
\sn(x,k)\to \tanh x\ \textrm{uniformly for $x$ in any compact interval as $k\to 1$}.
\]
Therefore, roughly speaking, (\ref{AE0}) converges to (\ref{S64E2}) as $k\to 1$.
We show that a solution of (\ref{AE0}) converges to that of (\ref{S64E2}) as $k\to 1$.
When $\alpha>0$, two independent solutions of (\ref{AE0}) are given by (\ref{ATE03}), {\it i.e.},
\[
\begin{cases}
\phi_k^{+,e}(x)=\sqrt{|\alpha+k^2\sn^2x|}\cos\left(\int_0^x\frac{\sqrt{\alpha(\alpha+1)(\alpha+k^2)}}{\alpha+k^2\sn^2s}ds\right),\\
\phi_k^{+,o}(x)=\sqrt{|\alpha+k^2\sn^2x|}\sin\left(\int_0^x\frac{\sqrt{\alpha(\alpha+1)(\alpha+k^2)}}{\alpha+k^2\sn^2s}ds\right).
\end{cases}
\]
By the dominated convergence theorem we see that, as $k\to 1$,
\[
\phi_k^{+,e}(x)\to \phi^{+,e}(x)\ \textrm{and}\ \phi_k^{+,o}(x)\to \phi^{+,o}(x),
\]
because of the integral formula
\[
\int_0^x\frac{\sqrt{\alpha}(\alpha+1)ds}{\alpha+\tanh^2s}
=\sqrt{\alpha}x+\tan^{-1}\left(\frac{\tanh x}{\sqrt{\alpha}}\right).
\]
When $\alpha=0$, we see that, as $k\to 1$,
\[
\phi^{(2)}_2(x)=\sn(x,k)\to \tanh x=\phi^{0,o}(x).
\]
When $\alpha=-k^2$, we see that, as $k\to 1$,
\[
\phi^{(2)}_1(x)=\cn(x,k)\to \sech x=\phi^{-1,e}(x).
\]
When $\alpha=-1$, we see that, as $k\to 1$,
\[
\phi^{(2)}_0(x)=\dn(x,k)\to \sech x=\phi^{-1,e}(x).
\]
In summary, (\ref{S64E2}) can be seen as the limit case of (\ref{AE0}) as $k\to 1$.
However, the domain in (\ref{S64E1}) is not the limit of the domain in (\ref{AE0}), and hence the eigenvalue relation does not exist.

\subsection{Scalar field equation with $p=2$}
We consider the periodic boundary value problem
\begin{equation}\label{S65E1}
\e^2u''-u+u^2=0\ \textrm{for}\ y\in\R/\Z.
\end{equation}
The problem (\ref{S65E1}) has positive solutions
\[
\e:=\frac{1}{4m(1-k^2+k^4)^{1/4}K(k)}\ \textrm{and}\ 
u_m(y):=\frac{1+k^2+\sqrt{1-k^2+k^4}-3k^2\sn^2(2mK(k)y+y_0)}{2\sqrt{1-k^2+k^4}}
\]
for $y_0\in\R$, $m=1,2,\ldots$ and $0<k<1$.
We consider the case $y_0=0$.
Let $x:=2mK(k)y$.
Then the linearization problem can be transformed into
\begin{equation*}
-\phi''+\left\{-4(1+k^2)+12k^2\sn^2x\right\}\phi
=4\sqrt{1-k^2+k^4}\mu\phi
\ \textrm{for}\ x\in\R/2mK(k)\Z.
\end{equation*}
Since $12=\ell(\ell+1)$, the asymptotic formula for (\ref{lame}) with $\ell=3$ is required.
Two independent solutions of the ODE in (\ref{lame}) are given by Proposition~\ref{S2P3} with Example~\ref{S2EX0}~(iii).
However, an analysis of the phase function $\int_0^x\frac{\sqrt{Q_3(\lambda)}}{\tXi_3(s,\lambda)}ds$, $\tXi_3(s,\lambda):=\Xi(s+\omega_3,\lambda)$, is difficult, since $\tXi_3(s,\lambda)$ is a cubic polynomial and the root formula is complicated.
The case $\ell=3$ is left open.

\section{Appendix: Complete elliptic integrals and elliptic functions}
\subsection{Complete elliptic integral}
Let $k\in [0,1)$ and $\nu\in\bbC$. The complete elliptic integrals of the first, second and third kind are defined by
\[
K(k):=\int_0^1\frac{ds}{\sqrt{(1-s^2)(1-k^2s^2)}},\ \ 
E(k):=\int_0^1\sqrt{\frac{1-k^2s^2}{1-s^2}}ds
\]
\begin{equation}\label{SAJE0}
\textrm{and}\ \ \Pi(\nu,k):=\int_0^1\frac{ds}{(1+\nu s^2)\sqrt{(1-s^2)(1-k^2s^2)}},
\end{equation}
respectively.
Then, $K(k)$ is a monotone increasing function in $k$,
\[
K(0)=\frac{\pi}{2}\ \textrm{and}\ \lim_{k\to 1^-}K(k)=\infty,
\]
and $E(k)$ is a monotone decreasing function in $k$,
\[
E(0)=\frac{\pi}{2}\ \textrm{and}\ \lim_{k\to 1^-}E(k)=1.
\]

\begin{lemma}\label{SAL2}
Let $k\in (0,1)$. Then,
\[
\lim_{k\to 1^-}\left(K(k)-\log\frac{1}{\sqrt{1-k^2}}-2\log 2\right)=0.
\]
Therefore, $1-k^2=16e^{-2K(k)}(1+o(1))$ as $k\to 1^-$.
\end{lemma}
See \cite[Eq.112.01 in p.11]{BF71} for Lemma~\ref{SAL2}.

\subsection{Jacobi's elliptic function}
Let $k\in (0,1)$.
Jacobi's elliptic function $\sn(x,k)$ is an odd, periodic and analytic function with the period $4K(k)$ as a function for the real domain, and the inverse of $\sn(x,k)$ is defined locally by
\[
x=\sn^{-1}(y,k):=\int_0^{y}\frac{ds}{\sqrt{(1-s^2)(1-k^2s^2)}}
\]
for $y\in [0,1]$.
The function $y=\sn(x,k)$ is a solution of
\[
\begin{cases}
y''+(1+k^2)y-2k^2y^3=0 & \textrm{for}\ x\in\R,\\
y(0)=0,\ y'(0)=1.
\end{cases}
\]
The function $\cn(x,k)$ is an even and $4K(k)$-periodic function defined locally by
\[
\cn(x,k):=\sqrt{1-\sn^2(x,k)},
\]
for $x\in[0,K(k)]$.
Then, $\sn^2(x,k)+\cn^2(x,k)=1$. Moreover, $y(x):=\cn(x,k)$ is a solution of
\[
\begin{cases}
y''+(1-2k^2)y+2k^2y^3=0 & \textrm{for}\ x\in\R,\\
y(0)=1,\ y'(0)=0.
\end{cases}
\]
The function $\dn (x,k)$ is an even and $2K(k)$-periodic positive function defined by
\[
\dn(x,k):=\sqrt{1-k^2\sn^2(x,k)}.
\]
Then, $k^2\sn^2(x,k)+\dn^2(x,k)=1$. 
Moreover, $y:=\dn(x,k)$ is a solution of
\[
\begin{cases}
y''-(2-k^2)y+2y^3=0 & \textrm{for}\ x\in\R,\\
y(0)=1,\ y'(0)=0.
\end{cases}
\]

Using the transformation $s=\sn(x,k)$ in (\ref{SAJE0}), we obtain the following expression of $\Pi(\nu,k)$:
\[
\Pi(\nu,k)=\int_0^{K(k)}\frac{dx}{1+\nu\sn^2(x,k)},
\]
where we used $\frac{d}{dx}\sn x=\cn x\dn x$ and $\sqrt{(1-\sn^2x)(1-k^2\sn^2x)}=\cn x\dn x$ for $0\le x\le K(k)$.

\subsection{Weierstrass's elliptic function}
Let $k\in (0,1)$.
In this paper we use Weierstrass's elliptic function only of the following form:
\[
\wp(z;2\omega_1,2\omega_3):=\frac{1}{z^2}+
\sum_{n^2+m^2\neq 0}\left\{
\frac{1}{(z-2m\omega_1-2n\omega_3)^2}-\frac{1}{(2m\omega_1+2n\omega_3)^2}\right\}
\]
for $z\in\bbC$, where
\[
\omega_1:=K(k)\ \ \textrm{and}\ \ \omega_3:=K(\sqrt{1-k^2})\sqrt{-1}.
\]
The function $\wp(z)$ has singularities at $z\in\{2m\omega_1+2n\omega_3\in\bbC;\ (n,m)\in\Z^2\}$ and it is doubly periodic in the sense
\[
\wp(z+2\omega_1)=\wp(z)=\wp(z+2\omega_3)\ \ \textrm{and}\ \ 
\wp'(z+2\omega_1)=\wp'(z)=\wp'(z+2\omega_3)
\]
Let $\omega_2:=-\omega_1-\omega_3$.
We define
\[
e_1:=\wp(\omega_1),\ e_2:=\wp(\omega_2)\ \textrm{and}\ e_3:=\wp(\omega_3).
\]
Then, it is known that
\begin{equation}\label{SAE1}
e_1=\frac{2-k^2}{3}>0,\ e_2=\frac{-1+2k^2}{3},\ e_3=\frac{-1-k^2}{3}<0,
\end{equation}
and hence $e_3<e_2<e_1$ and $e_1+e_2+e_3=0$.
See \cite[Eq.~(6.9.10) in p.163]{L89} for (\ref{SAE1}).
Let
\[
g_2:=-4(e_1e_2+e_2e_3+e_3e_1)\ \textrm{and}\ g_3:=4e_1e_2e_3.
\]
The following relation holds:
\[
\wp'(z)^2=4(\wp(z)-e_1)(\wp(z)-e_2)(\wp(z)-e_3)=4\wp(z)^3-g_2\wp(z)-g_3.
\]
These relations are used in the proof of Example~\ref{S2EX0}.
A reader can consult \cite[Chapter 6]{L89} for details of $\wp(z)$.

\subsection{A variant of the complete elliptic integral of the third kind}
Let $k\in (0,1)$.
We use the following variant of the complete elliptic integral of the third kind
\[
\calM(\alpha,k):=\int_0^{K(k)}\frac{\sqrt{\alpha(\alpha+1)(\alpha+k^2)}}{\alpha+k^2\sn^2(s,k)}ds
\]
for $\alpha\in (-1,-k^2)\cup (0,\infty)$.
Let $\nu:=k^2/\alpha$. Then, $\calM$ and $\Pi$ have the following relation:
\[
\calM(\alpha,k)=\sgn(\nu)\sqrt{\frac{(\nu+1)(\nu+k^2)}{\nu}}\int_0^{K(k)}\frac{ds}{1+\nu \sn^2(s,k)}
=\sgn(\nu)\sqrt{\frac{(\nu+1)(\nu+k^2)}{\nu}}\Pi(\nu,k)
\]
for $\nu\in (-1,-k^2)\cup(0,\infty)$.

The function $\calM$ has the following limits at the end points of $(-1,-k^2)\cup(0,\infty)$.
\begin{lemma}\label{SAL7}
Let $k\in (0,1)$ and $\alpha\in (-1,-k^2)\cup(0,\infty)$. Then, the following hold:\\
(i) $\disp\lim_{\alpha\to -1}\calM(\alpha,k)=0$.\\
(ii) $\disp\lim_{\alpha\to -k^2}\calM(\alpha,k)=-\frac{\pi}{2}$.\\
(iii) $\disp\lim_{\alpha\to 0}\calM(\alpha,k)=\frac{\pi}{2}$.\\
(iv) $\disp\lim_{\alpha\to\infty}\calM(\alpha,k)=\infty$.
\end{lemma}
(i) and (iv) are trivial.
Let $\nu:=k^2/\alpha$.
(ii) follows from
\begin{equation}\label{SAL7E1}
\lim_{\nu\to -1^+}\sqrt{1+\nu}\Pi(\nu,k)=\frac{\pi}{2\sqrt{1-k^2}}.
\end{equation}
(iii) follows from
\begin{equation}\label{SAL7E2}
\lim_{\nu\to\infty}\sqrt{1+\nu}\Pi(\nu,k)=\frac{\pi}{2}.
\end{equation}
See \cite[Lemma A.4]{WY15} for proofs of (\ref{SAL7E1}) and (\ref{SAL7E2}).\\

Lemma~\ref{SAL10}--\ref{SAL12} are used to calculate the limit of eigenvalues.
Those proofs can be found in \cite{WY15}.
\begin{lemma}\label{SAL10}
Let
\begin{equation}\label{SAL10E1}
J(\nu,k):=\int_0^{K(k)}\frac{\sqrt{\nu+1}ds}{1+\nu\sn^2(s,k)}-\frac{K(k)}{\sqrt{\nu+1}}.
\end{equation}
Then,
\[
\lim_{\nu\to\infty,\,k\to 1^-}J(\nu,k)=\frac{\pi}{2}.
\]
\end{lemma}

\begin{lemma}\label{SAL11}
Suppose that $\alpha$ is a continuous function on $(0,1)$ with $-1<\alpha(k)<-k^2$ for $k\in(0,1)$.
Assume that there exists $\alpha^*\in[0,1]$ such that
\[
\lim_{k\to 1^-}\frac{-\alpha(k)-k^2}{1-k^2}=\alpha^*.
\]
Then,
\[
\lim_{k\to 1^-}\calM(\alpha(k),k)=
\lim_{k\to 1^-}\int_0^{K(k)}\frac{\sqrt{\alpha(k)(\alpha(k)+1)(\alpha(k)+k^2)}}{\alpha(k)+k^2\sn^2(s,k)}ds
=-\frac{\pi}{2}+\tan^{-1}\sqrt{\frac{\alpha^*}{1-\alpha^*}}.
\]
\end{lemma}

\begin{lemma}\label{SAL13}
Suppose that $a>0$ and $b,b_0\in (0,1)$.
Then for each $k\in (0,1)$,
\[
\lim_{a\to 0^+,\,b\to b_0}\int_0^{K(k)}\frac{\sqrt{a}ds}{a+(b-\sn^2(s,k))^2}=
\frac{\pi}{2\sqrt{b_0(1-b_0)(1-k^2b_0)}}.
\]
\end{lemma}

\begin{lemma}\label{SAL12}
Suppose that $a>0$, $b$, $b_0\in (0,1)$ and $k\in (0,1)$. Let
\[
\tilde{J}(a,b,k):=\int_0^{K(k)}\frac{\sqrt{a}ds}{a+(b-\sn^2(s,k))^2}-\frac{\sqrt{a}}{a+(b-1)^2}K(k).
\]
Then,
\[
\lim_{a\to0^+,\,b\to b_0,\,k\to 1^-}\tilde{J}(a,b,k)=\frac{\pi}{2\sqrt{b_0}(1-b_0)}.
\]
\end{lemma}
\bigskip

\noindent{\bf Acknowledgements}\\
YM was supported by JSPS KAKENHI Grant Number 24K00530.
KT was supported by JSPS KAKENHI Grant Number 22K03368.
TW was supported by JSPS KAKENHI Grant Number 24K06814.\\

\noindent{\bf Data Availability}\\
Data sharing is not applicable to this article as no new data were created or analyzed in this study.\\

\noindent{\bf Conflict of interest}\\
The authors have no relevant financial or non-financial interests to disclose.\\


\end{document}